\documentclass[11pt]{amsart}
\usepackage{amsmath,amssymb,amsthm}
\usepackage[margin=1in]{geometry}
\usepackage[T1]{fontenc}
\usepackage{lmodern}
\usepackage[hidelinks]{hyperref}
\usepackage{orcidlink}

\newtheorem{theorem}{Theorem}[section]
\newtheorem{lemma}[theorem]{Lemma}
\newtheorem{proposition}[theorem]{Proposition}
\newtheorem{corollary}[theorem]{Corollary}
\theoremstyle{definition}

\theoremstyle{remark}
\newtheorem{remark}[theorem]{Remark}
\newtheorem*{remark*}{Remark}

\newcommand{\Wf}{\mathcal W}
\newcommand{\AT}{\mathcal A_T}
\newcommand{\BT}{\mathcal B_T}
\newcommand{\clow}{c_{p,q}}
\newcommand{\ch}{\operatorname{ch}}

\begin{document}

\title[Sharp comparison constants and equality cases on trees]{Sharp comparison constants and equality cases for Wolff-type functionals on trees and the half-line}

\author[Saikat Kanjilal]{Saikat Kanjilal\,\orcidlink{0000-0002-4359-8343}}
\address{Department of Mathematics, JIS University, Kolkata 700109, West Bengal, India}
\email{saikat.kanjilal.07@gmail.com}


\begin{abstract}
Let $T$ be a rooted tree, let $1<p<\infty$ and let $0<q<p$. For the weighted Hardy inequality from $\ell^p$ to $\ell^q(\mu)$ on $T$, the least constant $C_*$ is known to lie between $c_{p,q}\mathcal W$ and $\mathcal W$, where $\mathcal W$ is a functional of the discrete Wolff potential of $\mu$. We continue the study of these comparisons in three directions. First, on finite chains and on the half-line we find the best constants in the two comparisons of $\mathcal W$ with a Stieltjes functional $\mathcal B$ of Maz'ya--Rozin type. For $q<1$ this gives the best chain constant in $\mathcal B\le KC_*$. A direct test function proves this bound on the half-line, strictly when $0<\mathcal B<\infty$. For $1<q<p$ the factor $K^{-1}$ in the reverse bound $C_*\le K^{-1}\mathcal B$ is best possible on chains. Second, let $q\ne1$ and $0<C_*<\infty$. We characterize the equality cases in the comparisons of $\mathcal B_T$ and $\mathcal B$ with $C_*$ and of $C_*$ with $\mathcal W$. We also give explicit lower bounds for the deficits. One of them bounds $1-(C_*/\mathcal W)^q$ from below by the oscillation of the potential, weighted by the overlap of paths. Third, for $q\ne1$ a path estimate compares $\mathcal W$ with $\mathcal B_T$ on every tree of finite mass through a splitting quantity. For finite $\mathcal W$ we characterize its equality cases. We further prove sharp bounds that depend only on the depth of the tree, also for $C_*$.
\end{abstract}

\maketitle

\section{Introduction}

Let $1<p<\infty$ and $0<q<p$. The weighted Hardy inequality on the half-line in the case $q<p$ was characterized by Maz'ya and Rozin for $q\ge1$ \cite[Sections 1.3.3 and 1.3.7]{Ma11} and by Sinnamon \cite{Si91} and Sinnamon and Stepanov \cite{SS96} for $0<q<1$. Persson, Stepanov and Wall \cite[Theorem 1 and Corollary 3]{PSW07} gave scales of equivalent conditions for weights. Okpoti, Persson and Sinnamon \cite[Theorem 2.2]{OPS08} proved such an equivalence for general measures. Gogatishvili and Pick \cite{GP25} gave an elementary proof of the characterization. In these results the least constant is equivalent to the characterizing functional, with constants depending on $p$ and $q$ and, for the scales of \cite{PSW07,OPS08}, on the scale parameter. The constants are explicit in \cite{Ma11,Si91,SS96}. For $q=1$ the least constant equals the characterizing functional \cite[Section 1.3.3, Theorem 1]{Ma11}. To our knowledge, none of these constants has been shown to be sharp for $q\ne1$. On trees the case $1<q<p$ was characterized by Arcozzi \cite{Ar05} through the discrete Wolff potential. The survey of Arcozzi, Chalmoukis, Levi and Mozolyako \cite{ACLM23} treats the case $p=q$ on trees and contains, on homogeneous trees, the inequality of Muckenhoupt and Wheeden and the discrete Wolff inequality \cite[Theorem 13 and Proposition 14]{ACLM23}.

In \cite{Ka-tree} we proved that the least constant $C_*$ of the Hardy inequality on a tree satisfies $\clow\Wf\le C_*\le\Wf$, with $\clow=q^{1/p}((p-q)/(p-1))^{1/p'}$. Both factors are best possible. The lower one is approached by finite chains and is not attained for $q\ne1$. One of the aims of this paper is to determine the sharp constants and the equality cases in the comparisons that surround this result. We treat three questions.

The first concerns the Stieltjes functional $\mathcal B$ of \cite[(2.14)]{Ka26}, whose tree form is $\BT$. In \cite[Remark 6.5]{Ka-tree} we found the best constant in $\Wf\le K\AT$ on chains for a functional $\AT$ of Maz'ya--Rozin type. Theorem~\ref{thm:WB} gives the best constants in $\Wf\le d^{(b-1)/r}\mathcal B$ for $q>1$ and in $\mathcal B\le d^{(1-b)/r}\Wf$ for $q<1$, with $d=p/(p-q)$ and $b=q(p-1)/(p-q)$. Both bounds hold on finite chains and on the half-line for general measures and are not attained when the functionals are positive and finite. The proof reduces both inequalities to a moment inequality for one random variable. For $0<q\le1$ we also record the bound $\Wf\le d^{1/r}\mathcal A$ on the half-line with atoms. It is attained. For atomless $\sigma$ it is contained in \cite[Section 5.3]{Ka26}. The best chain constant in this bound is in \cite[Remark 6.5]{Ka-tree}. For $0<\mathcal B<\infty$ the bound $\mathcal B\le d^{1/r}\mathcal A$ that follows from \cite[Lemma 3.6]{Ka26} is an equality exactly when $\omega$ has no atoms in $\{\Sigma>0\}$ (Proposition~\ref{prop:BdA}). Theorem~\ref{thm:BC} determines the best constant $K$ in $\mathcal B\le KC_*$ on chains for $0<q<1$. For weights the inequality with this $K$ is the lower estimate in \cite[Theorem 1(3)]{Si91}, written with $\mathcal B$. Proposition~\ref{prop:direct} proves the lower bound for $C_*$ also by a direct test function on chains and on the half-line, without the Wolff functional. Its strictness comes from the fact that the constant in Hardy's inequality is not attained. For $1<q<p$ the reverse bound $C_*\le K^{-1}\mathcal B$ is due to Maz'ya and Rozin \cite[Section 1.3.3]{Ma11} for absolutely continuous $\sigma$ (see also \cite[Theorem 1(2)]{Si91}). Sinnamon \cite[Corollary 3.21]{Si22} proved it for general measures. Proposition~\ref{prop:revK} shows that $K^{-1}$ is best possible on finite chains and that the bound is strict on the half-line when $0<\mathcal B<\infty$. One absolutely continuous family on the half-line approaches the factors $d^{(b-1)/r}$, $d^{(1-b)/r}$, $K$, $K^{-1}$ and $\clow$ (Remark~\ref{rem:diffuse}).\looseness=-1

The second question concerns equality. For $1\le q<p$ the bound $\BT\le C_*$ holds on every tree, with equality for point masses \cite[Proposition 6.4]{Ka-tree}. On the half-line the bound $\mathcal B\le C_*$ and its equality for point masses are \cite[Theorem 2.6]{Ka26}. For $1<q<p$ we give a second proof of $\BT\le C_*$ by growing the weights $\sigma$ one vertex at a time. It yields an explicit gap $C_*^r-\BT^r$ whenever $C_*<\infty$ and two vertices carry mass (Theorem~\ref{thm:gap}). As a consequence, equality on a tree with $0<C_*<\infty$ holds only for point masses when $1<q<p$. On the half-line with $0<C_*<\infty$ equality holds exactly when the ancestral mass $\Sigma$ is constant almost everywhere on the active part of the output (Theorem~\ref{thm:lineeq}). For $0<q<1$ the reverse bounds $C_*\le\BT$ and $C_*\le\mathcal B$ have the same equality cases when $0<C_*<\infty$, with an explicit gap on trees (Proposition~\ref{prop:rigidq1} and Theorem~\ref{thm:lineeqq1}). In the same section we show that for $q\ne1$ and $\Wf<\infty$ the identity $C_*=\Wf$ holds only when the Wolff potential is constant on the support of $\mu$ (Theorem~\ref{thm:Weq}). The mechanism is the equality case of H\"older's inequality, as in Sinnamon's results on extremals in Schur's lemma \cite[Theorem 2.3 and Corollary 2.6]{Si02}. On the half-line the correct condition involves the active set $\{\Sigma>0\}$. Section~\ref{sec:quant} gives explicit lower bounds for the deficits. For $1<q<p$ the gap $C_*^r-\BT^r$ dominates $\mu(T)^d$ times the $d$-th power of the distance from $\mu/\mu(T)$ to the point masses (Corollary~\ref{cor:dist}). On the half-line the gap has a lower bound that depends only on the image of the output under $\Sigma$ (Corollary~\ref{cor:linegap}). For $0<q<1$ a Jensen-type term bounds $\Wf^r-C_*^r$ from below (Proposition~\ref{prop:Jensen}). For all $q\ne1$ Proposition~\ref{prop:stab} bounds $1-(C_*/\Wf)^q$ from below by the oscillation of the Wolff potential, weighted by the overlap of the paths. Remark~\ref{rem:star} shows that the overlap weight cannot be dropped. The quadratic order of this bound in the oscillation cannot be lowered (Remark~\ref{rem:quadorder}). For $0<q<1$ Corollaries~\ref{cor:distq1} and \ref{cor:linegapq1} are the counterparts of Corollaries~\ref{cor:dist} and \ref{cor:linegap}.

The third question is how much branching can separate $\Wf$ from $\BT$. For $q\ne1$ and $0<\mu(T)<\infty$ Theorem~\ref{thm:path} compares $\Wf^r$ with $\BT^r$ through a power of a quantity $\Xi$ that depends only on how the mass splits at each vertex. The estimate is attained on weighted regular trees of every depth. Theorem~\ref{thm:path}(4) characterizes its equality cases when $\Wf<\infty$. On trees of depth at most $n$ the identities in the proof of Theorem~\ref{thm:path} give the sharp bound $C_*\le\Wf\le(n+1)^{(b-1)/r}\BT$ for $q>1$. For $q<1$ a direct test gives $\BT\le(n+1)^{(1-b)/r}C_*$. Both factors are best possible, also for $C_*$. They are not attained for $n\ge1$ when the functionals are finite (Corollary~\ref{cor:depth}). For $q<1$ the factor $n+1$ in the bound for $C_*$ cannot be replaced by $\Xi$ (Remark~\ref{rem:normXi}).

To our knowledge, the sharp constants in Theorems~\ref{thm:WB} and \ref{thm:path}, the strictness and the optimality of $K$ in Theorem~\ref{thm:BC}, the equality test in Theorem~\ref{thm:path}(4) and the bound for $C_*$ in Corollary~\ref{cor:depth}(2) for $q<1$ are new. The same holds for the gap, the equality characterizations and the numbered quantitative bounds in Section~\ref{sec:eq}. The optimality of the order of the factor $\kappa_{p,q}$ in Theorem~\ref{thm:gap} and of the quadratic order in Proposition~\ref{prop:stab}, as well as the example in Remark~\ref{rem:normXi}, are also new to our knowledge. Section~\ref{sec:setting} recalls the notation of \cite{Ka-tree}. The online supplement contains Python scripts that test selected results numerically. No proof relies on them.\enlargethispage{3\baselineskip}

\section{Setting and notation}\label{sec:setting}

We use the notation of \cite{Ka-tree}. Let $T$ be a tree with a countable vertex set and root $o$. For vertices $x,y$ we write $y\le x$ if $y$ lies on the geodesic $P(x)=[o,x]$. Put $S(y)=\{x:x\ge y\}$, let $y^-$ be the parent of $y\ne o$ and let $\ch(y)$ be the set of children of $y$. The depth of $T$ is the supremum of the number of edges of $P(x)$. Let $\sigma:T\to(0,\infty)$ and $\mu:T\to[0,\infty)$ with $\mu\ne0$. For $g\ge0$ put $H(x)=\sum_{y\in P(x)}g(y)\sigma(y)$. The least constant $C_*\in[0,\infty]$ in
\begin{equation}\label{eq:hardy}
\Big(\sum_{x\in T}\mu(x)H(x)^q\Big)^{1/q}\le C\Big(\sum_{y\in T}g(y)^p\sigma(y)\Big)^{1/p}\qquad(g\ge0)
\end{equation}
is the constant of \cite[(1)]{Ka-tree}, written with $\varphi=g\sigma$ and $\sigma=\rho^{1-p'}$. Throughout
\[
p'=\frac p{p-1},\quad \theta=\frac1{p-1},\quad \frac1r=\frac1q-\frac1p,\quad b=\frac r{p'},\quad d=\frac rq=\frac p{p-q},\quad e=\frac rp=d-1.
\]
Then $dq=ep=r$, $e(p-1)=b$ and $1+\theta b=d$. Also $b>1$ when $q>1$, while $b<q<1$ when $q<1$. Put $M(y)=\mu(S(y))$, $\Sigma(y)=\sigma(P(y))$ with $\Sigma(o^-)=0$, $a_y=\sigma(y)M(y)^\theta$ and
\[
F(x)=W(\mu)(x)=\sum_{y\in P(x)}a_y,\qquad \Wf^r=\sum_x\mu(x)F(x)^b,\qquad \BT^r=\sum_yM(y)^d\big(\Sigma(y)^b-\Sigma(y^-)^b\big),
\]
and $\AT^r=\sum_x\mu(x)M(x)^e\Sigma(x)^b$. We have $0\cdot\infty=0$. The constant $\clow$ is as above. We use the following results of \cite{Ka-tree}.
\begin{itemize}
\item[(T1)] $\clow\Wf\le C_*\le\Wf$ for $0<q<p$. If $q\ne1$ and $\Wf<\infty$, then $C_*>\clow\Wf$. If $F$ takes one finite value on $\{\mu>0\}$, then $C_*=\Wf$ \cite[Theorem 1.1]{Ka-tree}.
\item[(T2)] For every $g\ge0$ and every $x$ with $\mu(x)>0$ and $F(x)<\infty$ we have $H(x)\le\Gamma(x)^{1/p}F(x)^{1/p'}$ with $\Gamma(x)=\sum_{y\in P(x)}g(y)^p\sigma(y)/M(y)$. Also $\sum_x\mu(x)F(x)^{1-p}H(x)^p\le\sum_xg(x)^p\sigma(x)$ \cite[Lemmas 2.1 and 1.2]{Ka-tree}.
\item[(T3)] $\sum_x\mu(x)\sum_{y\in P(x)}c(y)=\sum_yc(y)M(y)$ for $c\ge0$ \cite[(6)]{Ka-tree}.
\item[(T4)] With $A=\sum_x\mu(x)H(x)^q$ and $B=\sum_yg(y)^p\sigma(y)$,
\begin{equation}\label{eq:var}
C_*^r=\sup_{0\le g\in\ell^p(\sigma)}\Big(d\sum_x\mu(x)H(x)^q-e\sum_yg(y)^p\sigma(y)\Big),
\end{equation}
since $\sup_{v\ge0}(dAv^q-eBv^p)=A^dB^{-e}$ for $0<B<\infty$. The calculation of \cite[(16)]{Ka-tree} works for all $0<q<p$.
\item[(T5)] For $1\le q<p$ we have $\BT\le C_*$ on every tree, with equality for point masses \cite[Proposition 6.4]{Ka-tree}.
\end{itemize}
Testing \eqref{eq:hardy} with $g=\mathbf 1_{P(y)}$ gives the prefix bound $M(y)\le C_*^q\Sigma(y)^{-q/p'}$. If $M(y)=0$, then $\mu$ vanishes on $S(y)$. Such vertices change neither $C_*$ nor the three functionals and may be removed. A vertex $x$ with $\mu(x)>0$ is called charged.

\emph{The half-line.} Let $\sigma$ be a Borel measure on $(0,\infty)$ with $\Sigma(x)=\sigma((0,x])<\infty$ for $x>0$ and let $\omega$ be a $\sigma$-finite Borel measure on $(0,\infty)$. For nonnegative measurable $g$ let $C_*$ be the least constant in
\begin{equation}\label{eq:line}
\Big(\int_{(0,\infty)}H(x)^q\,d\omega(x)\Big)^{1/q}\le C\Big(\int g^p\,d\sigma\Big)^{1/p},\qquad H(x)=\int_{(0,x]}g\,d\sigma .
\end{equation}
Put $M(x)=\omega([x,\infty))$, $F(x)=\int_{(0,x]}M^\theta\,d\sigma$, $E=\{\Sigma>0\}$ and
\[
\Wf^r=\int F^b\,d\omega,\qquad \mathcal B^r=\int M^d\,d(\Sigma^b),\qquad \mathcal A^r=\int M^e\Sigma^b\,d\omega .
\]
Here $d(\Sigma^b)$ is the Lebesgue--Stieltjes measure of $\Sigma^b$. The functionals $\mathcal A$ and $\mathcal B$ are those of \cite[(2.5) and (2.14)]{Ka26}. We use $\mathcal B$ for all $0<q<p$. By \cite[Corollary 5.3]{Ka-tree} we have $\clow\Wf\le C_*\le\Wf$. A finite chain $v_1<\dots<v_n$ is the case $\sigma=\sum_i\sigma(v_i)\delta_i$ and $\omega=\sum_i\mu(v_i)\delta_i$ of \eqref{eq:line}. Then $C_*$, $\Wf$, $\mathcal A$ and $\mathcal B$ coincide with their tree versions by summation over the atoms \cite[proof of Corollary 5.3 and Section 6.1]{Ka-tree}. The prefix bound $M(x)\le C_*^q\Sigma(x)^{-q/p'}$ holds for $x\in E$. Since $E$ is a terminal interval and $\sigma$ vanishes outside $E$, the output outside $E$ contributes to neither side of \eqref{eq:line}, nor to $\Wf$ or $\mathcal B$.

We use the quantile of $\Sigma$ as in \cite[Lemma 5.2]{Ka-tree}. Let $S_\sigma=\sigma((0,\infty))$ and $x(u)=\inf\{x>0:\Sigma(x)\ge u\}$ for $0<u<S_\sigma$. By right continuity $x(u)\le x$ if and only if $u\le\Sigma(x)$. The image of the Lebesgue measure on $(0,\Sigma(x)]$ under $x(\cdot)$ is the restriction of $\sigma$ to $(0,x]$. If $\Sigma$ attains the value $S_\sigma\in(0,\infty)$, the same infimum defines $x(S_\sigma)$. The point $u=S_\sigma$ is Lebesgue null and is ignored in integrals with respect to $du$. The image of $bu^{b-1}du$ on $(0,S_\sigma)$ is $d(\Sigma^b)$, because both give the mass $\Sigma(y)^b$ to $(0,y]$. Through the quantile the half-line problem passes to Lebesgue input in both directions.

\begin{lemma}\label{lem:transport}
Let $\nu$ be the image under $\Sigma$ of the restriction of $\omega$ to $E$. For measurable $X\ge0$ on $(0,S_\sigma)$ put $\mathcal H(u)=\int_0^uX\,dt$.
\begin{enumerate}
\item If $g\ge0$ and $X=g\circ x$ on $(0,S_\sigma)$, then $\int X^p\,du=\int g^p\,d\sigma$ and $H(x)=\mathcal H(\Sigma(x))$ for every $x$.
\item For every $0\le X\in L^p(0,S_\sigma)$ there is $g\ge0$ with $\int g^p\,d\sigma\le\int X^p\,du$ and $H(x)=\mathcal H(\Sigma(x))$ for every $x$.
\item In both cases $\int H^q\,d\omega=\int\mathcal H^q\,d\nu$. In particular $C_*$ is the least constant in $(\int\mathcal H^q\,d\nu)^{1/q}\le C\|X\|_{L^p(0,S_\sigma)}$. Also $\nu([u,\infty))=M(x(u))$ for $0<u<S_\sigma$.
\end{enumerate}
\end{lemma}

\begin{proof}
Part (1) holds because the image of the Lebesgue measure on $(0,\Sigma(x)]$ under $x(\cdot)$ is the restriction of $\sigma$ to $(0,x]$. For (2) let $\lambda_X$ be the image of $X\,du$ under $x(\cdot)$. If $\sigma(A)=0$, then $x^{-1}(A)$ is Lebesgue null and $\lambda_X(A)=0$. Also $\lambda_X((0,x])=\mathcal H(\Sigma(x))<\infty$. Let $g$ be the Radon--Nikodym derivative of $\lambda_X$ with respect to $\sigma$. Then $H(x)=\lambda_X((0,x])=\mathcal H(\Sigma(x))$. For Borel $\varphi\ge0$ H\"older's inequality gives $\int g\varphi\,d\sigma=\int X\,(\varphi\circ x)\,du\le\|X\|_{L^p}\|\varphi\|_{L^{p'}(\sigma)}$. With $\varphi=\min(g,N)^{p-1}\mathbf 1_{(0,j]}$ this gives $\|\min(g,N)\mathbf 1_{(0,j]}\|_{L^p(\sigma)}\le\|X\|_{L^p}$. Letting $N$ and $j$ tend to $\infty$ proves (2). In (3) the identity follows from $H(x)=\mathcal H(\Sigma(x))$, since $H=0$ outside $E$. By (1) and (2) every input on one side has an input on the other side with the same output and no larger cost. Finally $\{x:\Sigma(x)\ge u\}=[x(u),\infty)$ gives $\nu([u,\infty))=M(x(u))$.
\end{proof}

\section{Sharp comparison of the Wolff and Stieltjes functionals}\label{sec:WB}

Put $\ell=p+b-1$. Then $\ell=(p-1)d$, $\ell-b=p-1$ and $\ell/d=p-1$.

\begin{theorem}\label{thm:WB}
Let $1<p<\infty$, $0<q<p$ and $q\ne1$. Let $\sigma$ and $\omega$ be as in \eqref{eq:line}.
\begin{enumerate}
\item If $q>1$, then $\Wf\le d^{(b-1)/r}\mathcal B$. If $0<\mathcal B<\infty$, the inequality is strict.
\item If $q<1$, then $\mathcal B\le d^{(1-b)/r}\Wf$. If $0<\Wf<\infty$, the inequality is strict.
\item Both factors are best possible on finite chains. More precisely, there are finite chains with $\Wf/\mathcal B$ arbitrarily close to $d^{(b-1)/r}$ when $q>1$, and with $\mathcal B/\Wf$ arbitrarily close to $d^{(1-b)/r}$ when $q<1$.
\end{enumerate}
\end{theorem}

Since a finite chain is a case of \eqref{eq:line}, parts (1) and (2) hold on finite chains with $\BT$ in place of $\mathcal B$. They fail on general trees. For $1<q<p$ the ratio $C_*/\BT$, and hence $\Wf/\BT$, is unbounded on spherically symmetric trees \cite[Proposition 6.2(2)]{Ka-tree}. For $0<q<1$ the ratio $\BT/C_*$, and hence $\BT/\Wf$, is unbounded \cite[Remark 6.3]{Ka-tree}. Section~\ref{sec:path} describes the dependence on branching.

\subsection{Flattening}
Let $x(u)$ be the quantile of Section~\ref{sec:setting}. For $0<u<S_\sigma$ put $f(u)=M(x(u))^\theta$ and $P(u)=\int_0^uf(t)\,dt$. Since $M$ is nonincreasing and $x(\cdot)$ is nondecreasing, $f$ is nonincreasing. Let $I_+=\{u:f(u)>0\}$, an initial subinterval of $(0,S_\sigma)$.

\begin{lemma}\label{lem:flat}
We have
\begin{equation}\label{eq:flatB}
\mathcal B^r=b\int_0^{S_\sigma}u^{b-1}f(u)^\ell\,du .
\end{equation}
If $P(u)<\infty$ for $0<u<S_\sigma$, then $F(x)=P(\Sigma(x))$ for every $x$ and
\begin{equation}\label{eq:flatW}
\Wf^r=b\int_{I_+}P(u)^{b-1}f(u)^p\,du .
\end{equation}
\end{lemma}

\begin{proof}
Since the image of $bu^{b-1}du$ under $x(\cdot)$ is $d(\Sigma^b)$, we get $\mathcal B^r=\int M(x(u))^dbu^{b-1}du$, which is \eqref{eq:flatB} because $\theta\ell=d$. Since the image of the Lebesgue measure on $(0,\Sigma(x)]$ is $\sigma$ restricted to $(0,x]$, we get $F(x)=\int_0^{\Sigma(x)}M(x(u))^\theta du=P(\Sigma(x))$. The function $P$ is absolutely continuous and nondecreasing with $P(0)=0$ and $P'=f$ almost everywhere. The chain rule gives $P(U)^b=\int_0^UbP^{b-1}f\,du$, where the integrand is taken to be zero on $\{P=0\}$. Indeed, $f=0$ almost everywhere on that set. By Tonelli's theorem
\[
\Wf^r=\int P(\Sigma(x))^bd\omega(x)=\int_0^{S_\sigma}bP(u)^{b-1}f(u)\,\omega(\{x:\Sigma(x)\ge u\})\,du .
\]
Since $\{x:\Sigma(x)\ge u\}=[x(u),\infty)$, the last factor is $M(x(u))=f(u)^{p-1}$. The integrand vanishes outside $I_+$.
\end{proof}

\begin{lemma}\label{lem:moment}
Suppose $0<\mathcal B<\infty$. Then $P$ is finite. Let $\pi$ be the probability measure on $I_+$ with density $bu^{b-1}f(u)^\ell\mathcal B^{-r}$. Put $Z(u)=P(u)/(uf(u))$ on $I_+$. Then $Z\ge1$, $\mathbb E_\pi Z^{\ell-1}<\infty$, $\mathbb E_\pi Z^\ell<\infty$ and
\begin{equation}\label{eq:moment}
\mathbb E_\pi Z^\ell\le d\,\mathbb E_\pi Z^{\ell-1},\qquad \frac{\Wf^r}{\mathcal B^r}=\mathbb E_\pi Z^{b-1}.
\end{equation}
\end{lemma}

\begin{proof}
For $0<t<S_\sigma$ put $\mathcal B_t=b\int_0^ts^{b-1}f(s)^\ell ds$. Since $f$ is nonincreasing, $\mathcal B_t\ge t^bf(t)^\ell$. For $u\le t$ this gives $f(u)\le\mathcal B_t^{1/\ell}u^{-b/\ell}$, hence
\begin{equation}\label{eq:Psmall}
P(t)\le\frac{\ell}{\ell-b}\,\mathcal B_t^{1/\ell}\,t^{1-b/\ell}.
\end{equation}
The bound \eqref{eq:Psmall} shows that $P$ is finite. Since $f$ is nonincreasing, $P(u)\ge uf(u)$, which is $Z\ge1$. Lemma~\ref{lem:flat} and $u^{b-1}f^\ell Z^{b-1}=P^{b-1}f^p$ on $I_+$ give the identity for $\Wf^r/\mathcal B^r$. On $I_+$ we have
\[
u^{b-1}f^\ell Z^\ell=u^{-p}P^\ell,\qquad u^{b-1}f^\ell Z^{\ell-1}=u^{1-p}P^{\ell-1}f .
\]
Let $0<\varepsilon<v$ with $v\in I_+$. Integration by parts gives
\begin{equation}\label{eq:ibp}
(p-1)\int_\varepsilon^vu^{-p}P^\ell\,du=\ell\int_\varepsilon^vu^{1-p}P^{\ell-1}f\,du-v^{1-p}P(v)^\ell+\varepsilon^{1-p}P(\varepsilon)^\ell .
\end{equation}
By \eqref{eq:Psmall} and $\ell-b=p-1$, the last term is at most $(\ell/(\ell-b))^\ell\mathcal B_\varepsilon$, which tends to $0$ as $\varepsilon\to0$. Call the two integrals in \eqref{eq:ibp} $J_\varepsilon$ and $K_\varepsilon$. Both are finite. If $\ell\le1$, then $Z^{\ell-1}\le1$ and $K_\varepsilon\le\mathcal B^r/b$. If $\ell>1$, H\"older's inequality with the exponents $\ell/(\ell-1)$ and $\ell$ gives $K_\varepsilon\le J_\varepsilon^{(\ell-1)/\ell}(\mathcal B^r/b)^{1/\ell}$. In both cases \eqref{eq:ibp} bounds $J_\varepsilon$ uniformly in $\varepsilon$ and $v$. Letting $\varepsilon\to0$ and $v$ increase to $\sup I_+$, monotone convergence gives the finiteness of both moments. Dropping the term $-v^{1-p}P(v)^\ell\le0$ in \eqref{eq:ibp} and using $\ell/(p-1)=d$ gives the inequality in \eqref{eq:moment}.
\end{proof}

\begin{proof}[Proof of Theorem~\ref{thm:WB}(1) and (2)]
\emph{Step 1. The case $0<\mathcal B<\infty$.} For $t>0$ the function $(1-t^{1-b})/(b-1)$ is strictly concave with derivative $t^{-b}$. Its tangent at $1$ and $p>1$ give
\[
 \frac{1-t^{1-b}}{b-1}\le t-1\le t^{p-1}(t-1).
\]
Equality requires $t=1$. Multiply by $t^{b-1}$ and put $t=Z/d$. By \eqref{eq:moment},
\[
 \frac{d^{1-b}\Wf^r/\mathcal B^r-1}{b-1}
 \le \mathbb E_\pi\big[(Z/d)^{\ell-1}(Z/d-1)\big]\le0 .
\]
Equality would give $Z=d$ almost everywhere on $I_+$. Then $(u^{1-p}P^\ell)'=0$ almost everywhere there. This function is locally absolutely continuous and tends to zero at zero by \eqref{eq:Psmall}, contrary to $P>0$ on $I_+$. The signs of $b-1$ give the two strict bounds. If $\mathcal B=0$, then $f=0$ almost everywhere by \eqref{eq:flatB}, which gives $P\equiv0$ and $\Wf=0$ by \eqref{eq:flatW}. This proves (1), since the case $\mathcal B=\infty$ is immediate there.

\emph{Step 2. Reduction for (2).} If $\Wf=\infty$ there is nothing to prove. Let $\Wf<\infty$. If $E$ is empty, then $\sigma=0$ and both functionals vanish. Otherwise choose $c_n\in E$ decreasing to $\inf E$, with $c_n=\inf E$ for all $n$ when $\inf E\in E$. Let $\omega_n$ be the restriction of $\omega$ to $[c_n,n]$. If $M(c_n)=0$, then $\omega_n=0$. If $M(c_n)>0$, then $F\ge F(c_n)\ge M(c_n)^\theta\Sigma(c_n)>0$ on $[c_n,\infty)$, which gives $\omega([c_n,\infty))\le\Wf^rF(c_n)^{-b}<\infty$. It follows that $\omega_n$ is finite and that $\mathcal B(\omega_n)^r\le\omega_n((0,\infty))^d\Sigma(n)^b<\infty$. Since the tail of $\omega_n$ is at most $M$, we have $\Wf(\omega_n)\le\Wf$. The measure $d(\Sigma^b)$ is carried by $E$. For $y\in E$ the inclusion $[y,\infty)\subset E=\bigcup_n[c_n,n]$ shows that the tail of $\omega_n$ at $y$ increases to $M(y)$. Monotone convergence gives $\mathcal B(\omega_n)\uparrow\mathcal B$. Step 1 applied to $\omega_n$ (or the trivial case $\mathcal B(\omega_n)=0$) gives $\mathcal B(\omega_n)\le d^{(1-b)/r}\Wf$. Letting $n\to\infty$ proves the inequality. In particular $\mathcal B<\infty$. If $0<\Wf<\infty$, then $\mathcal B>0$, because $\mathcal B=0$ forces $\Wf=0$ as in Step 1. Step 1 then yields strictness.
\end{proof}

\subsection{Sharpness on chains}
We use the chains of \cite[Section 4]{Ka-tree}. Put $\gamma=q/p'$, so that $b=d\gamma$. Fix $h>0$ and $N\ge1$, let $s_k=e^{kh}$ and let $T$ be the chain $v_0<\dots<v_N$ with $\sigma(v_0)=1$, $\sigma(v_k)=s_k-s_{k-1}$ for $k\ge1$ and $\mu(v_k)=s_k^{-\gamma}-s_{k+1}^{-\gamma}$. Then $\Sigma(v_k)=s_k$ and $M(v_k)=s_k^{-\gamma}-s_{N+1}^{-\gamma}$, so that
\[
M(v_k)^d=s_k^{-b}\big(1-e^{-\gamma(N+1-k)h}\big)^d .
\]
For $k\ge1$ the $k$-th term of $\BT^r$ is $(1-e^{-bh})(1-e^{-\gamma(N+1-k)h})^d$. The term with $k=0$ lies in $[0,1]$. With $(1-u)^d\ge1-du$ we obtain
\begin{equation}\label{eq:Bchain}
(1-e^{-bh})\Big(N-\frac d{e^{\gamma h}-1}\Big)\le\BT^r\le1+N(1-e^{-bh}).
\end{equation}

\begin{proof}[Proof of Theorem~\ref{thm:WB}(3)]
Let $m=\lfloor\sqrt N\rfloor$ and put $A_h=(1-e^{-h})/(1-e^{-h/d})$ and $Y_k=e^{-kh/d}+A_h(1-e^{-kh/d})$. Since $\gamma\theta=1-1/d$, a geometric sum shows that $F(v_k)$ becomes $s_k^{1/d}Y_k$ when every $M(v_j)$ is replaced by $s_j^{-\gamma}\ge M(v_j)$. For $j\le k\le N-m$ we have $M(v_j)\ge(1-e^{-\gamma mh})s_j^{-\gamma}$. It follows that
\[
(1-e^{-\gamma mh})^\theta Y_k\le s_k^{-1/d}F(v_k)\le Y_k\qquad(0\le k\le N-m).
\]
The upper bound holds for all $k\le N$. Since $\mu(v_k)=(1-e^{-\gamma h})s_k^{-\gamma}$ and $b/d=\gamma$, we have $\Wf^r=(1-e^{-\gamma h})\sum_{k=0}^N\big(s_k^{-1/d}F(v_k)\big)^b$. Also $1\le Y_k\le A_h$ and $Y_k\to A_h$ as $k\to\infty$. As $N\to\infty$ we have $m\to\infty$ and $m/N\to0$. Then $\Wf^r/N\to(1-e^{-\gamma h})A_h^b$ as $N\to\infty$. With \eqref{eq:Bchain} we obtain
\[
\lim_{N\to\infty}\frac{\Wf^r}{\BT^r}=\frac{1-e^{-\gamma h}}{1-e^{-bh}}\,A_h^b\longrightarrow\frac\gamma b\,d^b=d^{b-1}\qquad(h\to0).
\]
The computation does not use the sign of $q-1$. For $q>1$ this limit gives part (3). For $q<1$ it gives $\BT^r/\Wf^r\to d^{1-b}$ in the iterated limit, which proves part (3).
\end{proof}

\begin{remark*}
For $q>1$ a lower bound for the limit in the proof above also follows from \cite[Lemma 4.2]{Ka-tree}. With $m=\lfloor\sqrt N\rfloor$ and $a=1-q/p=1/d$ that lemma gives $\Wf^r\ge(e^{\gamma h}-1)d^be^{-bh}(1+o(1))N$ as $N\to\infty$ with $h$ fixed. By \eqref{eq:Bchain} the lower limit of $\Wf^r/\BT^r$ is at least $(e^{\gamma h}-1)e^{-bh}d^b/(1-e^{-bh})$, which tends to $(\gamma/b)\,d^b=d^{b-1}$ as $h\to0$.
\end{remark*}

\subsection{Consequences}
For $q>1$ Theorem~\ref{thm:WB} refines \cite[Remark 6.5]{Ka-tree}, where the least constant in $\Wf\le K\AT$ on chains was found to be $d^{1/p'}$ for $1\le q<p$. By Tonelli's theorem and \cite[Lemma 3.6]{Ka26} we have $\mathcal B\le d^{1/r}\mathcal A$, as noted in \cite[Section 6.1]{Ka-tree}. With $(b-1)/r+1/r=1/p'$ we obtain the following.

\begin{corollary}\label{cor:WA}
Let $1<q<p$. On finite chains and on the half-line, $\Wf\le d^{(b-1)/r}\mathcal B\le d^{1/p'}\mathcal A$. The first inequality is strict when $0<\mathcal B<\infty$. On finite chains the constant $d^{(b-1)/r}$ is best possible in the first inequality and $d^{1/p'}$ is best possible in $\Wf\le d^{1/p'}\mathcal A$.
\end{corollary}

The sharpness of $d^{1/p'}$ is \cite[Remark 6.5]{Ka-tree}. On the half-line the bound $\Wf\le d^{1/p'}\mathcal A$ for $1\le q<p$ was obtained in \cite[Section 6.3]{Ka-tree} from \cite[Theorem 2.5]{Ka26}. For $0<q\le1$ the analogue reads as follows.

\begin{proposition}\label{prop:WAq1}
Let $0<q\le1$. On the half-line $\Wf\le\mathcal B\le d^{1/r}\mathcal A$. The factor $d^{1/r}=(r/q)^{1/r}$ is attained by $\sigma=\delta_1$ and $\omega$ the Lebesgue measure on $(2,3)$.
\end{proposition}

\begin{proof}
If $\mathcal B=\infty$ there is nothing to prove. If $\mathcal B=0$, then $\Wf=0$. Let $0<\mathcal B<\infty$. For $q<1$ we have $b<1$. Then $Z\ge1$ gives $\Wf^r/\mathcal B^r=\mathbb E_\pi Z^{b-1}\le1$. For $q=1$ we have $b=1$ and $\ell=p$. Then \eqref{eq:flatB} and \eqref{eq:flatW} coincide. The second inequality follows from Tonelli's theorem and \cite[Lemma 3.6]{Ka26}, as noted before Corollary~\ref{cor:WA}. In the example $\Sigma=\mathbf 1_{[1,\infty)}$ and $M(x)=3-x$ on $[2,3]$. Then $F=M(1)^\theta=1$ on $[2,3]$, $\Wf^r=1$ and $\mathcal A^r=\int_2^3(3-x)^e\,dx=1/(e+1)=1/d$.
\end{proof}

On trees the bound $\Wf\le\BT$ for $0<q\le1$ is in \cite[Section 6.1]{Ka-tree}. The best chain constant in $\Wf\le K\AT$ for $0<q\le1$ is $(r/q)^{1/r}$ \cite[Remark 6.5]{Ka-tree}. For atomless $\sigma$ the bound $\Wf^r\le(r/q)\mathcal A^r$ and the optimality of $(r/q)^{1/r}$ are shown in \cite[Section 5.3]{Ka26}. For $0<q<1$ Proposition~\ref{prop:WAq1} adds atoms of $\sigma$ and attainment. For $q=1$ both are in \cite[proof of Theorem 2.5(3)]{Ka26}, because $\Wf=C_*$ there.

Tonelli's theorem and \cite[Lemma 3.6]{Ka26} give $\mathcal B\le d^{1/r}\mathcal A$ for all $0<q<p$. We add its equality case.

\begin{proposition}\label{prop:BdA}
Let $0<q<p$ and let $\sigma,\omega$ be as in \eqref{eq:line} with $0<\mathcal B<\infty$. Then $\mathcal B\le d^{1/r}\mathcal A$, with equality if and only if $\omega$ has no atoms in $E$.
\end{proposition}

\begin{proof}
For $y\in E$ the measure $d(\Sigma^b)$ gives the mass $\Sigma(y)^b>0$ to $(0,y]$, where $M\ge M(y)$. Since $\mathcal B<\infty$, $M$ is finite on $E$. Since $\Sigma(x)^b=d(\Sigma^b)((0,x])$, Tonelli's theorem gives $\mathcal A^r=\int I(y)\,d(\Sigma^b)(y)$ with $I(y)=\int_{[y,\infty)}M^e\,d\omega$. The measure $d(\Sigma^b)$ is carried by $E$. Fix $y\in E$ and put $m=M(y)$. For $0<s<m$ the set $O_s=\{x\ge y:M(x)\le s\}$ is a terminal interval with infimum $c_s$. Then $\omega(O_s)$ equals $M(c_s)$ or $\lim_{x\downarrow c_s}M(x)$. In both cases $\omega(O_s)\le s$, as in the proof of \cite[Lemma 3.6]{Ka26}. The layer cake formula gives
\[
I(y)=\int_0^mes^{e-1}\big(m-\omega(O_s)\big)\,ds\ge\int_0^mes^{e-1}(m-s)\,ds=\frac{m^d}d .
\]
If $\omega$ has no atom in $[y,\infty)$, then $M$ is continuous on $[y,\infty)$ and tends to $0$ at $\infty$. Then $M(c_s)=s$ and $O_s=[c_s,\infty)$, which gives $I(y)=m^d/d$. If $\omega(\{x_0\})>0$ for some $x_0\ge y$, then $O_s=(x_0,\infty)$ and $\omega(O_s)=M(x_0)-\omega(\{x_0\})<s$ for $M(x_0)-\omega(\{x_0\})<s<M(x_0)$. Then $I(y)>m^d/d$. Integration over $E$ gives $\mathcal A^r\ge\mathcal B^r/d$. If $\omega$ has an atom $x_0\in E$, the strict inequality holds for every $y\in E$ with $y\le x_0$. These $y$ carry the mass $\Sigma(x_0)^b>0$ of $d(\Sigma^b)$. As $\mathcal B<\infty$, the inequality is then strict. Without atoms in $E$ we have $I=M^d/d$ on $E$, which gives equality.
\end{proof}

For absolutely continuous $\omega$ this contains the identity $\mathcal B^r=d\mathcal A^r$ used after Theorem~\ref{thm:BC}.

\section{The Stieltjes functional below one}\label{sec:BC}

For $0<q<1$ the functional $\mathcal B$ still controls $C_*$ on the half-line up to constants, by the results of Sinnamon \cite{Si91} and Sinnamon and Stepanov \cite{SS96} together with \cite[Theorem 2.2]{OPS08}. For weights, Gogatishvili and Pick \cite{GP25} use the functional $\mathcal B$ as the criterion for every $0<q<p$. On trees $C_*\le\BT$ but $\BT/C_*$ is unbounded \cite[Remark 6.3]{Ka-tree}. Put
\[
K_{p,q}=\frac{d^{(1-b)/r}}{\clow}.
\]
A direct computation shows
\begin{equation}\label{eq:Kid}
\big(q(p')^{q-1}\big)^{1/q}b^{-1/r}=q^{1/q}(p')^{1/p'}r^{-1/r}=\clow d^{(b-1)/r}=K_{p,q}^{-1}.
\end{equation}
Indeed, the first equality uses $b=r/p'$ and $1/q-1/r=1/p$. For the second write $(p-q)/(p-1)=qp'/r$ and $d=r/q$. Then $\clow d^{(b-1)/r}=q^{1/p}(qp'/r)^{1/p'}(r/q)^{(b-1)/r}$. The exponents combine by $b/r=1/p'$ and $1/p+1/r=1/q$.

\begin{theorem}\label{thm:BC}
Let $1<p<\infty$ and $0<q<1$. On finite chains and on the half-line, $\mathcal B\le K_{p,q}C_*$. If $0<C_*<\infty$, the inequality is strict. The constant $K_{p,q}$ is best possible on finite chains.
\end{theorem}

\begin{proof}
If $C_*=\infty$ there is nothing to prove. Let $C_*<\infty$. By \cite[Corollary 5.3]{Ka-tree}, $\Wf\le C_*/\clow<\infty$. Theorem~\ref{thm:WB}(2) gives $\mathcal B\le d^{(1-b)/r}\Wf\le K_{p,q}C_*$. If $C_*>0$, then $\Wf\ge C_*>0$ and the first inequality is strict.

For sharpness take the chains of Section~\ref{sec:WB}. By \cite[Lemma 4.1]{Ka-tree}, $C_*^r\le\big(q(p')^{q-1}\big)^{r/q}(N+1)h$. With \eqref{eq:Bchain} we obtain
\[
\limsup_{N\to\infty}\frac{C_*^r}{\BT^r}\le\big(q(p')^{q-1}\big)^{r/q}\frac h{1-e^{-bh}}\longrightarrow\frac{\big(q(p')^{q-1}\big)^{r/q}}b\qquad(h\to0).
\]
By \eqref{eq:Kid} the right side is $K_{p,q}^{-r}$.
\end{proof}

For weights the lower bound for $C_*$ in Theorem~\ref{thm:BC} is due to Sinnamon. Let $\sigma$ and $\omega$ be absolutely continuous with $C_*<\infty$. Then $M$ is continuous and finite on $E$. Tonelli's theorem gives $\mathcal B^r=d\mathcal A^r$. In this case \cite[Theorem 1(3)]{Si91} gives $C_*\ge(p')^{1/p'}q^{1/p}\mathcal A$, which is $\mathcal B\le K_{p,q}C_*$ by \eqref{eq:Kid} and $d=r/q$. His proof, like the one below, does not use the Wolff functional. The test function below is obtained by Lemma~\ref{lem:transport}(2) from a profile $X$ whose $p$-th power is proportional to the integrand of $\mathcal B^r$ in \eqref{eq:flatB}. On finite chains it is the cell average of $X$. Up to a constant factor and a change of variables, $X$ is the test function in the proof of \cite[Theorem 2.4]{SS96}, which reappears in the proof of \cite[Theorem 3.9]{Si22}. In both places it yields only the smaller factor $(1-q/p)K_{p,q}^{-1}$.

\begin{proposition}\label{prop:direct}
Let $1<p<\infty$ and $0<q<1$. On finite chains and on the half-line, $C_*\ge\big(q(p')^{q-1}\big)^{1/q}b^{-1/r}\mathcal B$. If $0<\mathcal B<\infty$, the inequality is strict.
\end{proposition}

\begin{proof}
We first record Hardy's inequality and its strictness. Let $0\le X\in L^p(0,\infty)$ and $\mathcal H(u)=\int_0^uX\,dt$. Minkowski's inequality applied to $\mathcal H(u)/u=\int_0^1X(tu)\,dt$ gives Hardy's inequality
\[
\|\mathcal H(u)/u\|_{L^p}\le\int_0^1t^{-1/p}dt\,\|X\|_{L^p}=p'\|X\|_{L^p}.
\]
Let $X\ne0$. For $0<A<u$ H\"older's inequality gives $\mathcal H(u)\le\|X\|_{L^p(0,u)}u^{1/p'}$ and $\mathcal H(u)\le\mathcal H(A)+\|X\|_{L^p(A,\infty)}u^{1/p'}$. Hence $\mathcal H(u)^pu^{1-p}$ tends to $0$ at $0$ and at $\infty$. Integration by parts gives $\int_0^\infty(\mathcal H/u)^p\,du=p'\int_0^\infty(\mathcal H/u)^{p-1}X\,du$. Equality in Hardy's inequality would force equality in H\"older's inequality for the last integral, that is $\mathcal H=p'uX$ almost everywhere. Then $u^{-1/p'}\mathcal H(u)$ is constant and $X$ is a positive multiple of $u^{-1/p}$, which is not in $L^p(0,\infty)$. This proves that Hardy's inequality is strict for every nonzero $X$.

Now let $\sigma,\omega$ be as in \eqref{eq:line}. This includes finite chains. There is nothing to prove if $\mathcal B=0$. Let $0<\mathcal B<\infty$, let $\nu$ be as in Lemma~\ref{lem:transport} and put $m(u)=\nu([u,\infty))$ and $S=S_\sigma$. By Lemma~\ref{lem:transport}(3) and \eqref{eq:flatB} we have $\mathcal B^r=b\int_0^Su^{b-1}m(u)^d\,du$. In particular $m<\infty$ on $(0,S)$. Put $X(u)=(m(u)u^{q-1})^{1/(p-q)}$ for $0<u<S$, $X=0$ on $[S,\infty)$ and $\mathcal H(u)=\int_0^uX\,dt$. Since $X^p=m^du^{b-1}$, we get $\mathcal P:=\int_0^\infty X^p\,du=\mathcal B^r/b$. Lemma~\ref{lem:transport}(2) gives $g\ge0$ with $\int g^p\,d\sigma\le\mathcal P$ and $\int H^q\,d\omega=\int\mathcal H^q\,d\nu$. On a finite chain $g$ is the cell average of $X$.

The set $I=\{X>0\}$ is an initial subinterval of $(0,S)$. Also $\mathcal H>0$ on $(0,\infty)$. For $\varepsilon>0$ the chain rule gives $(\mathcal H(u)+\varepsilon)^q-\varepsilon^q=\int_0^uq(\mathcal H+\varepsilon)^{q-1}X\,dt$. Since $q<1$, the integrand increases as $\varepsilon\downarrow0$. Monotone convergence gives $\mathcal H(u)^q=\int_0^uq\mathcal H^{q-1}X\,dt$. Since $\nu((t,\infty))=m(t)$ for all but countably many $t$, Tonelli's theorem gives
\[
\int H^q\,d\omega=q\int_Im\,\mathcal H^{q-1}X\,du=q\int_IX^p\,R^{q-1}\,du,\qquad R(u)=\frac{\mathcal H(u)}{uX(u)},
\]
where we used $X^{p-q}=mu^{q-1}$ on $I$. By H\"older's inequality and the strict form of Hardy's inequality,
\[
\int_IX^pR\,du=\int_0^\infty X^{p-1}\frac{\mathcal H(u)}u\,du\le\|X\|_{L^p}^{p-1}\Big\|\frac{\mathcal H(u)}u\Big\|_{L^p}<p'\mathcal P .
\]
The function $t\mapsto t^{q-1}$ is convex and strictly decreasing. Jensen's inequality for the probability measure $X^pdu/\mathcal P$ on $I$ gives $\int_IX^pR^{q-1}du>\mathcal P(p')^{q-1}$. Since $1-q/p=q/r$, we obtain
\[
C_*^q\ge\frac{\int H^q\,d\omega}{\big(\int g^p\,d\sigma\big)^{q/p}}>q(p')^{q-1}\mathcal P^{1-q/p}=q(p')^{q-1}\big(\mathcal B^r/b\big)^{q/r}.
\]

Finally, let $\mathcal B=\infty$ and suppose $C_*<\infty$. Since $\Sigma(x(u))\ge u$, the prefix bound gives $m(u)\le C_*^qu^{-q/p'}$. Let $\nu_j$ be the restriction of $\nu$ to $[1/j,j]$. By Lemma~\ref{lem:transport}(3) the least constant for the Lebesgue measure on $(0,S)$ as input and $\nu_j$ as output is at most $C_*$. The tail of $\nu_j$ is at most $C_*^qj^{q/p'}$ and vanishes beyond $j$. Its functional $\mathcal B_j=\big(b\int_0^Su^{b-1}\nu_j([u,\infty))^d\,du\big)^{1/r}$ is finite. By the case already proved, $\big(q(p')^{q-1}\big)^{1/q}b^{-1/r}\mathcal B_j\le C_*$. Monotone convergence gives $\mathcal B_j\uparrow\mathcal B=\infty$, which is a contradiction.
\end{proof}

By \eqref{eq:Kid}, Proposition~\ref{prop:direct} is the inequality $\mathcal B\le K_{p,q}C_*$ of Theorem~\ref{thm:BC}, with strict inequality when $0<\mathcal B<\infty$. Its proof uses neither the Wolff potential nor the comparison of Section~\ref{sec:WB}. The strictness comes from the fact that the constant $p'$ in Hardy's inequality is not attained. On the chains of Section~\ref{sec:WB} the test of Proposition~\ref{prop:direct} is asymptotically optimal, by the sharpness part of Theorem~\ref{thm:BC}.

For $0<q<1$ the bound $C_*\le\Wf$, Proposition~\ref{prop:WAq1} and Theorem~\ref{thm:BC} give
\[
C_*\le\mathcal B\le K_{p,q}C_*
\]
on finite chains and on the half-line. On trees the first inequality is \cite[Remark 6.3]{Ka-tree}. It is an equality when $\omega$ is a point mass. Indeed, for $\omega=c\,\delta_a$ both $C_*^r$ and $\mathcal B^r$ equal $c^d\Sigma(a)^b$. The constant $K_{p,q}$ is best possible on finite chains. On trees with $0<q<1$, let $\mathcal Z$ be a finite antichain and for each $z\in\mathcal Z$ let $Q_z$ be a finite path that starts at $z$ and moves away from the root. Move the mass of each $x\in S(z)$ to the last vertex of $Q_z$ on $P(x)$ and discard the mass outside the sets $S(z)$. The tail of the chain $Q_z$ at $y$ is then $M(y)$. An input supported on the union of the paths $Q_z$ has on the tree at least the output it has on these chains. For $C_*<\infty$ the tails are finite by the prefix bound. Write $C_z$ for the least constant of the chain $Q_z$. Nearly optimal inputs on the chains with costs proportional to $C_z^r$ give $C_*^r\ge\sum_zC_z^r$, since $q+rq/p=r$. Theorem~\ref{thm:BC} on each chain then gives $\mathcal L\le C_*$ (trivially if $C_*=\infty$), where $\mathcal L$ is $K_{p,q}^{-1}$ times the supremum over all such choices of $\big(\sum_{z\in\mathcal Z}\sum_{y\in Q_z}M(y)^d\big((\Sigma(y)-\Sigma(z^-))^b-(\Sigma(y^-)-\Sigma(z^-))^b\big)\big)^{1/r}$.

On a finite chain $v_1<\dots<v_N$ every nonempty antichain is a single vertex and every path $Q_z$ is a segment $v_i,\dots,v_j$. Put $\Sigma(v_0)=0$ and $S_i(k)=\Sigma(v_k)-\Sigma(v_{i-1})$. Summation by parts writes the sum of the segment as
\[
M(v_j)^dS_i(j)^b+\sum_{k=i}^{j-1}\big(M(v_k)^d-M(v_{k+1})^d\big)S_i(k)^b .
\]
The coefficients are nonnegative and $S_i(k)\le\Sigma(v_k)$. After replacing $S_i(k)$ by $\Sigma(v_k)$ and adding the terms with $k<i$, summation by parts returns $\sum_{k\le j}M(v_k)^d\big(\Sigma(v_k)^b-\Sigma(v_{k-1})^b\big)\le\BT^r$. The whole chain attains $\BT^r$. It follows that $\mathcal L=K_{p,q}^{-1}\BT$ on finite chains. By Theorem~\ref{thm:BC} we get $\mathcal L<C_*$ when $0<C_*<\infty$, with $\sup\mathcal L/C_*=1$ over finite chains. On trees the ratio $C_*/\mathcal L$ is unbounded. Let $T$ be the full binary tree of depth $n$, let $\mu$ be uniform on the $2^n$ leaves with $\mu(T)=1$ and let $\Sigma(i)=M(i)^{-\theta}=2^{j\theta}$ at the level $j$. Then $a_o=1$ and $a_i=1-2^{-\theta}$ for $i\ne o$. The potential equals $1+n(1-2^{-\theta})$ on every leaf. By (T1), $C_*=\Wf=(1+n(1-2^{-\theta}))^{1/p'}$. Each term in the definition of $\mathcal L$ is at most $M(y)^d\Sigma(y)^b=M(y)$, because $\theta b=d-1$. Along a path that starts at $z$ these bounds add up to less than $2M(z)$. The sets $S(z)$, $z\in\mathcal Z$, are disjoint, which gives $\sum_zM(z)\le1$. Then $\mathcal L\le2^{1/r}K_{p,q}^{-1}$, while the root alone gives $\mathcal L\ge K_{p,q}^{-1}$. The ratio $C_*/\mathcal L$ is of exact order $n^{1/p'}$.

\begin{proposition}\label{prop:revK}
Let $1<p<\infty$ and $1<q<p$. On finite chains and on the half-line
\[
\mathcal B\le C_*\le K_{p,q}^{-1}\mathcal B .
\]
On finite chains the factor $K_{p,q}^{-1}$ is best possible. If $0<\mathcal B<\infty$, the second inequality is strict.
\end{proposition}

For weights the second inequality is the upper estimate in \cite[Theorem 1(2)]{Si91}, written with $\mathcal B$. For general measures it is \cite[Corollary 3.21]{Si22} with $\alpha=1$, since his functional $C_0$ equals $K_{p,q}^{-1}\mathcal B$. Its optimality on the half-line is \cite[Theorem 2.5(2) and Remark 5.3]{Ka26}.

\begin{proof}
The first inequality is (T5) on chains and \cite[Theorem 2.6]{Ka26} on the half-line. For the second there is nothing to prove if $\mathcal B=\infty$. Let $\mathcal B<\infty$ and let $g\ge0$ with $\int g^p\,d\sigma<\infty$. For $0<u<S_\sigma$ put $X(u)=g(x(u))$ and $m(u)=M(x(u))$. Extend $X$ by $0$ and put $\mathcal H(u)=\int_0^uX\,dt$. By Lemma~\ref{lem:transport}(1), $\int X^p\,du=\int g^p\,d\sigma$ and $H(x)=\mathcal H(\Sigma(x))$. Since $q>1$, the chain rule gives $\mathcal H(v)^q=\int_0^vq\mathcal H^{q-1}X\,du$. Tonelli's theorem and $\omega(\{\Sigma\ge u\})=m(u)$ give, as in the proof of Lemma~\ref{lem:flat},
\[
\int H^q\,d\omega=q\int_0^{S_\sigma}\big(m(u)u^{q-1}\big)\Big(\frac{\mathcal H(u)}u\Big)^{q-1}X(u)\,du .
\]
The exponents $d$, $p/(q-1)$ and $p$ satisfy $1/d+(q-1)/p+1/p=1$. Since $d(q-1)=b-1$ and $m^d=f^\ell$, \eqref{eq:flatB} gives $\int_0^{S_\sigma}(mu^{q-1})^d\,du=\mathcal B^r/b$. H\"older's inequality and Hardy's inequality $\|\mathcal H(u)/u\|_{L^p}\le p'\|X\|_{L^p}$ from the proof of Proposition~\ref{prop:direct} give
\[
\int H^q\,d\omega\le q\big(\mathcal B^r/b\big)^{1/d}\Big\|\frac{\mathcal H(u)}u\Big\|_{L^p}^{q-1}\|X\|_{L^p}\le q(p')^{q-1}\big(\mathcal B^r/b\big)^{q/r}\Big(\int g^p\,d\sigma\Big)^{q/p}.
\]
By \eqref{eq:Kid} this is $C_*\le K_{p,q}^{-1}\mathcal B$.

Now let $0<\mathcal B<\infty$. Then $0<C_*\le\Wf<\infty$ by the first inequality, Section~\ref{sec:setting} and Theorem~\ref{thm:WB}(1). The attainment step in the proof of Theorem~\ref{thm:Weqline} gives a maximizer $g$ of unit norm. Its $X$ is nonzero. By the proof of Proposition~\ref{prop:direct}, Hardy's inequality is strict for this $X$, because equality would make $X$ a positive multiple of $u^{-1/p}$, which is not in $L^p(0,\infty)$. Since $q>1$ and $\mathcal B>0$, the displayed bound is strict as well, which gives $C_*<K_{p,q}^{-1}\mathcal B$.

For optimality take the chains of Theorem~\ref{thm:WB}(3) with $q>1$. By (T1), $C_*/\BT\ge\clow\Wf/\BT$. Here $\Wf/\BT$ comes arbitrarily close to $d^{(b-1)/r}$. By \eqref{eq:Kid}, $\clow d^{(b-1)/r}=K_{p,q}^{-1}$.
\end{proof}

With the display before Proposition~\ref{prop:revK}, all four factors in $C_*\le\mathcal B\le K_{p,q}C_*$ for $q<1$ and $\mathcal B\le C_*\le K_{p,q}^{-1}\mathcal B$ for $q>1$ are best possible on finite chains. On trees of finite mass Corollary~\ref{cor:depth} gives $C_*\le\Xi^{(b-1)/r}\BT$ for $q>1$, with equality on the trees of Theorem~\ref{thm:path}(3).

\begin{remark}\label{rem:diffuse}
The factors $d^{(b-1)/r}$ and $d^{(1-b)/r}$ in Theorem~\ref{thm:WB} and the lower factor $\clow$ in (T1) are approached by one absolutely continuous family on the half-line. The same family approaches the factors $K_{p,q}$ and $K_{p,q}^{-1}$ in Theorem~\ref{thm:BC} and Proposition~\ref{prop:revK}. It is the continuous form of the chains of \cite[Section 4]{Ka-tree}. Let $0<q<p$, let $\sigma$ be the Lebesgue measure on $(0,\infty)$ and let $d\omega=\gamma u^{-1-\gamma}\mathbf 1_{[1,R]}(u)\,du$ with $\gamma=q/p'$ and $R>1$. Put $L=\log R$, $k_0=\max(1,\theta)$ and $k_C=\big(q(p')^{q-1}\big)^d$. We claim
\begin{gather*}
bL-d^2\le\mathcal B^r\le bL+1,\qquad \gamma d^b\Big(L-\max(1,b)\Big(d+\frac{k_0}{\gamma(1+b)}\Big)\Big)\le\Wf^r\le\gamma d^bL,\\
k_C\big(L-d\max(1,q)p'\big)\le C_*^r\le k_CL .
\end{gather*}
By \eqref{eq:Kid} we have $k_C/b=K_{p,q}^{-r}$. Also $\gamma d^b/b=d^{b-1}$ and $k_C/(\gamma d^b)=\clow^r$. As $R\to\infty$ the ratios $\Wf^r/\mathcal B^r$, $C_*^r/\mathcal B^r$ and $C_*^r/\Wf^r$ tend to $d^{b-1}$, $K_{p,q}^{-r}$ and $\clow^r$, with relative errors $O(1/\log R)$.

Here $M(u)=\max(1,u)^{-\gamma}-R^{-\gamma}$ for $0<u\le R$ and $M=0$ on $(R,\infty)$. Since $\gamma d=b$, the substitution $u=e^s$ gives $\mathcal B^r=(1-R^{-\gamma})^d+b\int_0^L(1-e^{-\gamma(L-s)})^d\,ds$. Bernoulli's inequality $(1-y)^d\ge1-dy$ and $bd/\gamma=d^2$ give the bounds for $\mathcal B^r$. Let $1\le x\le R$. We use $\gamma\theta=1-1/d$ and $1-k_0y\le(1-y)^\theta\le1$ for $0\le y\le1$. The upper bound gives $F(x)\le1+d(x^{1/d}-1)\le dx^{1/d}$. The lower bound and $\int_1^xt^{1/d-1+\gamma}dt\le x^{1/d+\gamma}/(1/d+\gamma)$ give $F(x)\ge dx^{1/d}-d-k_0dR^{-\gamma}x^{1/d+\gamma}/(1+b)$. Since $0\le F(x)\le dx^{1/d}$, we can write $F(x)=dx^{1/d}(1-\eta(x))$ with
\[
0\le\eta(x)\le\min\Big\{1,\ x^{-1/d}+\frac{k_0}{1+b}\Big(\frac xR\Big)^\gamma\Big\}.
\]
Since $b/d=\gamma$, we have $\Wf^r=\gamma d^b\int_1^R(1-\eta(x))^bx^{-1}\,dx$. The bounds $1-\max(1,b)\eta\le(1-\eta)^b\le1$, $\int_1^Rx^{-1-1/d}dx\le d$ and $\int_1^R(x/R)^\gamma x^{-1}dx\le1/\gamma$ give the bounds for $\Wf^r$. For $C_*$ let $g\ge0$ and put $X(t)=e^{t/p}g(e^t)$ for $t\in\mathbb R$. Then $\int X^p\,dt=\int g^p\,du$ and $H(e^s)=\int_{-\infty}^sX(t)e^{t/p'}dt$. The substitution $u=e^s$ and $\gamma=q/p'$ give
\[
\int H^q\,d\omega=\gamma\int_0^L(k*X)(s)^q\,ds,\qquad k(s)=e^{-s/p'}\mathbf 1_{\{s\ge0\}},\quad \int k=p'.
\]
H\"older's inequality on $(0,L)$ with the exponents $p/q$ and $r/q$ and Young's inequality bound the right side by $\gamma L^{q/r}(p')^q\|X\|_{L^p}^q$. Raising to the power $d=r/q$ gives the upper bound for $C_*^r$. The input with $X=\mathbf 1_{(0,L)}$ has cost $L$ and gives $(k*X)(s)=p'(1-e^{-s/p'})$ on $(0,L)$. The bound $(1-y)^q\ge1-\max(1,q)y$ gives $C_*^q\ge\gamma(p')^qL^{-q/p}\big(L-\max(1,q)p'\big)$. Raising to the power $d$ and Bernoulli's inequality give the lower bound, which is trivial for $L<\max(1,q)p'$.
\end{remark}

\section{Rigidity and equality cases}\label{sec:eq}

\subsection{Growing the weights}
Throughout this subsection, $1<q<p$ and $T$ is finite with $M(y)>0$ for every $y$. Enumerate the vertices as $v_1=o,v_2,\dots,v_n$ so that each parent precedes its children. For $1\le j\le n$ let $T_j=\{v_1,\dots,v_j\}$. It contains the ancestors of its elements. For $x\in T$ let $\mathrm{pr}_j(x)$ be the last vertex of $P(x)$ that lies in $T_j$. Put $\mu_j(v)=\mu(\{x:\mathrm{pr}_j(x)=v\})$ for $v\in T_j$. The mass of each vertex outside $T_j$ is moved to its last ancestor in $T_j$. For $0<s\le\sigma(v_j)$ let $V_j(s)$ be $C_*^r$ for the tree $T_j$ with the masses $\mu_j$ and the weights $\sigma$ on $T_{j-1}$ and $s$ at $v_j$. Put $V_1(0)=0$ and $V_j(0)=V_{j-1}(\sigma(v_{j-1}))$ for $j\ge2$. Then $V_n(\sigma(v_n))=C_*^r$, so that
\begin{equation}\label{eq:telescope}
C_*^r=\sum_{j=1}^n\big(V_j(\sigma(v_j))-V_j(0)\big).
\end{equation}

\begin{lemma}\label{lem:stage}
Fix $j$, write $y=v_j$ and let $0<s\le\sigma(y)$. Put $\Sigma_s=\Sigma(y^-)+s$ and $h(s)=(M(y)\Sigma_s^{q-1})^{1/(p-q)}$.
\begin{enumerate}
\item $V_j(s)\ge V_j(0)$. Also \eqref{eq:var} for the stage data has a maximizer $g$.
\item Every maximizer satisfies $g(w)^{p-1}=\sum_{x\in T_j,\,x\ge w}\mu_j(x)H(x)^{q-1}$ for $w\in T_j$. Also $g(y)>0$, $g(w)\ge g(y)$ for $w\le y$ and $g(y)^p=h(s)^pZ^{d(q-1)}$ with $Z=H(y)/(\Sigma_sg(y))\ge1$.
\item For $s<s'\le\sigma(y)$ and every maximizer $g$ at $s$, $V_j(s')\ge V_j(s)+(s'-s)\,b\,g(y)^p$.
\item If $\tau\ge0$ and every maximizer at every $s\in(0,\sigma(y))$ satisfies $g(y)^p\ge(1+\tau)h(s)^p$, then
\[
V_j(\sigma(y))-V_j(0)\ge(1+\tau)M(y)^d\big(\Sigma(y)^b-\Sigma(y^-)^b\big).
\]
\end{enumerate}
\end{lemma}

\begin{proof}
(1) For $j\ge2$ let $g$ be an input for the stage $j-1$ with full weights. Extend it by $g(y)=0$. The masses of $S(y)$, which were at $y^-$, are now at $y$, where $H(y)=H(y^-)$. Outputs and costs are unchanged, which gives $V_j(s)\ge V_j(0)$. For $j=1$ this is trivial. Let $\Phi(g)$ be the expression in \eqref{eq:var}. Let $\|g\|$ be the norm of $g$ in $\ell^p$ with the stage weights and let $\Sigma'$ be the largest ancestral mass for these weights. H\"older's inequality gives $H(x)\le\|g\|(\Sigma')^{1/p'}$. Then $\Phi(g)\le d\mu(T)(\Sigma')^{q/p'}\|g\|^q-e\|g\|^p$, which tends to $-\infty$ as $\|g\|\to\infty$. Since $\Phi$ is continuous on a finite-dimensional space, a maximizer exists.

(2) Since $q>1$, the map $t\mapsto\Phi(g+t\mathbf 1_{\{w\}})$ is differentiable for $t>-g(w)$, with derivative $r\sigma(w)\big(\sum_{x\ge w}\mu_j(x)H(x)^{q-1}-g(w)^{p-1}\big)$ at $t=0$. We used $dq=ep=r$. If $g(w)>0$ the derivative vanishes. If $g(w)=0$ it is at most $0$, which forces the sum to vanish. This proves the identity. All of $S(y)$ is carried by $y$ in the stage $j$. This gives $\mu_j(y)=M(y)$ and $g(y)^{p-1}=M(y)H(y)^{q-1}$. If $H(y)=0$, then $t\mapsto\Phi(g+t\mathbf 1_{\{y\}})$ exceeds $\Phi(g)$ by at least $dM(y)(ts)^q-et^ps>0$ for small $t>0$, since $q<p$. This proves $H(y)>0$, which gives $g(y)>0$. For $w\le y$ the sum defining $g(w)^{p-1}$ contains the one for $y$, which gives $g(w)\ge g(y)$. Then $H(y)\ge\Sigma_sg(y)$, that is $Z\ge1$. Finally $g(y)^{p-q}=M(y)H(y)^{q-1}g(y)^{1-q}=h(s)^{p-q}Z^{q-1}$ with $p/(p-q)=d$.

(3) Let $H(o^-)=0$. For fixed $g$ the parameter $s$ enters $\Phi$ only through $dM(y)(H(y^-)+sg(y))^q-eg(y)^ps$. This is a convex function of $s$, since $q\ge1$. Its derivative at $s$ is $rg(y)M(y)H(y)^{q-1}-eg(y)^p=(r-e)g(y)^p=bg(y)^p$ by (2). This gives $V_j(s')\ge\Phi_{s'}(g)\ge\Phi_s(g)+(s'-s)bg(y)^p$.

(4) Let $0<\varepsilon<\sigma(y)$ and $\varepsilon=s_0<s_1<\dots<s_L=\sigma(y)$. By (3), $V_j(\sigma(y))-V_j(\varepsilon)\ge(1+\tau)\sum_i(s_{i+1}-s_i)bh(s_i)^p$. As the mesh tends to zero the right side tends to $(1+\tau)\int_\varepsilon^{\sigma(y)}bh(s)^p\,ds$, because $h$ is continuous. By (1), $V_j(\varepsilon)\ge V_j(0)$. Let $\varepsilon\to0$ and use $bh(s)^p=bM(y)^d\Sigma_s^{b-1}$, since $p(q-1)/(p-q)=b-1$.
\end{proof}

With $\tau=0$, Lemma~\ref{lem:stage}(4) and \eqref{eq:telescope} give $C_*^r\ge\BT^r$ on finite trees. This is a second proof of \cite[Proposition 6.4]{Ka-tree} for $1<q<p$. It needs no gluing of approximate maximizers. We now quantify the surplus. For $0<\rho\le1$ put
\[
f_\rho(t)=\Big[1+\rho\big((1+2^{q-p}\rho^{q-1}t)^\theta-1\big)\Big]^{d(q-1)},\qquad \kappa_{p,q}(\rho)=\min\Big\{2^p-1,\ \inf_{0<t\le1}\frac{f_\rho(t)-1}t\Big\}.
\]
Since $f_\rho$ is smooth and increasing with $f_\rho(0)=1$ and $f_\rho'(0)>0$, we have $\kappa_{p,q}(\rho)>0$. Since $f_\rho(t)$ increases with $\rho$, the function $\kappa_{p,q}$ is nondecreasing. Also $f_\rho(t)-1\ge\kappa_{p,q}(\rho)\min(1,t)$ for all $t\ge0$.

\begin{theorem}\label{thm:gap}
Let $1<p<\infty$, $1<q<p$ and $C_*<\infty$. Let $Y$ be a finite set of vertices $y\ne o$ with $M(y)>0$. For each $y\in Y$ let $w_y<y$ and suppose $m_y=M(w_y)-M(y)>0$. Then
\[
C_*^r-\BT^r\ge\sum_{y\in Y}\kappa_{p,q}\Big(\frac{\Sigma(w_y)}{\Sigma(y)}\Big)\min\Big(1,\frac{m_y}{M(y)}\Big)M(y)^d\big(\Sigma(y)^b-\Sigma(y^-)^b\big).
\]
\end{theorem}

\begin{proof}
All tails are finite by the prefix bound. Also $\BT\le C_*$ by (T5). First let $T$ be finite with $M>0$ everywhere. Fix $y=v_j\in Y$, write $w=w_y$, $m=m_y$ and $\rho=\Sigma(w)/\Sigma(y)$. Let $g$ be a maximizer at some $s\in(0,\sigma(y))$. Every $x\in S(w)\setminus S(y)$ satisfies $w\le\mathrm{pr}_j(x)$ and $\mathrm{pr}_j(x)\notin S(y)$. Since $g(w')\ge g(y)$ for $w'\le w$, we have $H(\mathrm{pr}_j(x))\ge H(w)\ge\Sigma(w)g(y)$. Lemma~\ref{lem:stage}(2) gives, for every $w'\le w$,
\[
g(w')^{p-1}\ge M(y)H(y)^{q-1}+mH(w)^{q-1}\ge g(y)^{p-1}\big(1+m\Sigma(w)^{q-1}g(y)^{q-p}\big).
\]
Hence $H(y)\ge\Sigma(w)g(y)(1+m\Sigma(w)^{q-1}g(y)^{q-p})^\theta+(\Sigma_s-\Sigma(w))g(y)$, so that
\[
Z\ge1+\frac{\Sigma(w)}{\Sigma_s}\Big[\big(1+m\Sigma(w)^{q-1}g(y)^{q-p}\big)^\theta-1\Big]\ge1+\rho\Big[\big(1+m\Sigma(w)^{q-1}g(y)^{q-p}\big)^\theta-1\Big].
\]
If $g(y)\le2h(s)$, then $m\Sigma(w)^{q-1}g(y)^{q-p}\ge2^{q-p}(\Sigma(w)/\Sigma_s)^{q-1}m/M(y)\ge2^{q-p}\rho^{q-1}m/M(y)$. Then Lemma~\ref{lem:stage}(2) gives $g(y)^p/h(s)^p=Z^{d(q-1)}\ge f_\rho(m/M(y))$. If $g(y)>2h(s)$, then $g(y)^p/h(s)^p>2^p$. In both cases $g(y)^p\ge(1+\tau)h(s)^p$ with $\tau=\kappa_{p,q}(\rho)\min(1,m/M(y))$. Lemma~\ref{lem:stage}(4) at the stages $y\in Y$, the case $\tau=0$ at the other stages and \eqref{eq:telescope} prove the theorem for finite trees.

For a general tree enumerate the vertices and let $T_n$ be the union of the paths $P(v_1),\dots,P(v_n)$, so that $Y$ and all $w_y$ lie in $T_n$ for large $n$. Put $\mu_n=\mu\mathbf 1_{T_n}$. The least constant for $\mu_n$ is at most $C_*$ and equals the least constant on the finite tree $T_n$ \cite[proof of Proposition 6.4]{Ka-tree}. Monotone convergence gives $\BT(\mu_n)\uparrow\BT$. The tails $M_n(y)$ and $m_{y,n}=M_n(w_y)-M_n(y)$ converge to $M(y)$ and $m_y$, while $\Sigma$ does not change. Since $(m,z)\mapsto\min(z^d,mz^{d-1})$ is continuous, the right side for $\mu_n$ converges to the right side for $\mu$. The theorem for the finite trees $T_n$, after removing the vertices with zero tail, gives the claim in the limit.
\end{proof}

\begin{corollary}\label{cor:rigid}
Let $1<q<p$ and $0<C_*<\infty$. Then $\BT=C_*$ if and only if $\mu$ is a point mass.
\end{corollary}

\begin{proof}
For a point mass equality holds by (T5). Let $x_1\ne x_2$ carry mass and let $v$ be the last common vertex of $P(x_1)$ and $P(x_2)$. After relabeling, $x_1\ne v$. Let $y$ be the child of $v$ on $P(x_1)$ and $w_y=v$. Then $M(y)\ge\mu(x_1)>0$ and $m_y\ge\mu(x_2)>0$, since $x_2\in S(v)\setminus S(y)$. Theorem~\ref{thm:gap} gives $\BT<C_*$.
\end{proof}

Corollary~\ref{cor:rigid} upgrades the equality clause of \cite[Proposition 6.4]{Ka-tree} to a characterization. For $q=1$ we have $\BT=\Wf=C_*$ on every tree \cite[Section 6.1]{Ka-tree} (see also \cite[Lemma 5.1]{Pa24} for $C_*=\BT$ with finite $\mu$). Only the endpoint $q=1$ must be excluded. For $0<q<1$ the reverse bound $C_*\le\BT$ is again an equality exactly for point masses when $C_*<\infty$ (Proposition~\ref{prop:rigidq1}).

The order of $\kappa_{p,q}(\rho)$ as $\rho\to0$ cannot be improved. Put $A=2^{q-p}$. For $0<t\le1$ we have $0<A\rho^{q-1}t\le A\rho^{q-1}$. Since $d(q-1)=b-1$, two Taylor expansions give $f_\rho(t)-1=(b-1)\theta A\rho^qt\,(1+O(\rho^{q-1}))$ uniformly in $t$. It follows that $\kappa_{p,q}(\rho)=(b-1)\theta2^{q-p}\rho^q(1+o(1))$. Now let $0<\rho<1$, let $0<t\le1$ and let $T$ be the chain $v_1<v_2$ with $\sigma(v_1)=\rho$, $\sigma(v_2)=1-\rho$, $\mu(v_1)=t$ and $\mu(v_2)=1$. Theorem~\ref{thm:gap} with $Y=\{v_2\}$ and $w_{v_2}=v_1$ gives $C_*^r-\BT^r\ge\kappa_{p,q}(\rho)t(1-\rho^b)$. By Lemma~\ref{lem:stage}(1) at the last stage, \eqref{eq:var} has a maximizer $g$. The expression in \eqref{eq:var} at $\lambda g$ is maximal at $\lambda=1$. Since $dq=ep$, the output and the cost of $g$ coincide. Since $d-e=1$, the value $C_*^r$ equals this cost. Lemma~\ref{lem:stage}(2) gives $g(v_1)\ge g(v_2)>0$, $g(v_2)^{p-1}=H(v_2)^{q-1}$ and $g(v_1)^{p-1}=tH(v_1)^{q-1}+H(v_2)^{q-1}$. Put $u=g(v_1)/g(v_2)$ and $z=1+\rho(u-1)$. Then $H(v_1)=\rho ug(v_2)$, $H(v_2)=zg(v_2)$, $g(v_2)^p=z^{b-1}$ and
\[
u^{p-1}-1=t\Big(\frac{\rho u}z\Big)^{q-1},\qquad C_*^r=z^{b-1}\big(1+\rho(u^p-1)\big).
\]
Since $1\le z\le u$, the first identity gives $u=1+O(\rho^{q-1})$ and then $u-1=\theta t\rho^{q-1}(1+O(\rho^{q-1}))$, uniformly in $t$. With $(p+b-1)\theta=d$ we get $C_*^r=1+dt\rho^q(1+O(\rho^{q-1}))$. Also $\BT^r=1+\rho^b((1+t)^d-1)$ with $(1+t)^d-1\le(2^d-1)t$, while $b-q=q(q-1)/(p-q)>0$. The gap $C_*^r-\BT^r$ is $dt\rho^q(1+o(1))$ uniformly in $t$. Any factor that can replace $\kappa_{p,q}(\rho)$ in Theorem~\ref{thm:gap} is at most $d\rho^q(1+o(1))$. Only the constant $(b-1)\theta2^{q-p}<d$ leaves room for improvement.

\subsection{Equality on the half-line}
For $1\le q<p$ the bound $\mathcal B\le C_*$ in \eqref{eq:line} and its equality for point masses are \cite[Theorem 2.6]{Ka26}. A second proof of the bound is given in \cite[Remark 6.6]{Ka-tree}.

\begin{theorem}\label{thm:lineeq}
Let $1<q<p$ and let $\sigma,\omega$ be as in \eqref{eq:line} with $0<C_*<\infty$. Then $\mathcal B=C_*$ if and only if there is $u_0>0$ with $\Sigma(x)=u_0$ for $\omega$-almost every $x\in E$.
\end{theorem}

In particular $\sigma=\delta_1$ with $\omega$ the Lebesgue measure on $(2,3)$ gives equality, although $\omega$ is not a point mass. On the half-line the output $\omega$ can spread over an interval on which no input is added.

We use a discretization in the spirit of \cite[Remark 6.6]{Ka-tree}. Let $G=\{s_1<\dots<s_L\}\subset(0,\infty)$ with $\Sigma(s_L)>0$. Put $s_0=0$ and $s_{L+1}=\infty$. Let $I$ be the set of $i\le L$ with $\Sigma(s_i)>\Sigma(s_{i-1})$. Let $\mathcal C_G$ be the chain with vertices $v_i$, $i\in I$, in increasing order, with $\sigma(v_i)=\Sigma(s_i)-\Sigma(s_{i-1})$ and $\mu(v_i)=\omega([s_i,s_{i^+}))$, where $i^+$ is the next element of $I$ or $L+1$. Since $\Sigma(s_i)=\Sigma(s_{i-1})$ for $i\notin I$, the chain has $\Sigma(v_i)=\Sigma(s_i)$, $\Sigma(v_i^-)=\Sigma(s_{i-1})$ and $M(v_i)=M(s_i)$. Each $s_i$ with $i\in I$ lies in $E$. We assume $C_*<\infty$. The masses are then finite by the prefix bound and may all vanish. A mass of $\omega$ at $x\in[s_i,s_{i+1})$ is carried by $v_{i'}$ with $i'=\max\{i''\in I:i''\le i\}$. It is discarded if there is no such $i'$.

\begin{lemma}\label{lem:disc}
The least constant of $\mathcal C_G$ is at most $C_*$, and
\[
\BT(\mathcal C_G)^r=\sum_{i=1}^LM(s_i)^d\big(\Sigma(s_i)^b-\Sigma(s_{i-1})^b\big)=\int_{(0,s_L]}M(s_G^+(x))^d\,d(\Sigma^b)(x),
\]
where $s_G^+(x)=\min\{s\in G:s\ge x\}$.
\end{lemma}

\begin{proof}
For $g$ on $\mathcal C_G$ let $\tilde g=g(v_i)$ on $(s_{i-1},s_i]$ for $i\in I$ and $\tilde g=0$ elsewhere. Then $\int\tilde g^p\,d\sigma=\sum_ig(v_i)^p\sigma(v_i)$. If $x\in[s_i,s_{i^+})$ with $i\in I$, then $\int_{(0,x]}\tilde g\,d\sigma\ge\int_{(0,s_i]}\tilde g\,d\sigma=H(v_i)$. The output of $\tilde g$ in \eqref{eq:line} then dominates the output of $g$ on the chain. The formula for $\BT$ follows from the values of $\Sigma$ and $M$ on the chain, since the indices outside $I$ contribute zero.
\end{proof}

\begin{proof}[Proof of Theorem~\ref{thm:lineeq}]
\emph{Sufficiency.} Let $\Sigma=u_0$ $\omega$-almost everywhere on $E$. Put $x_0=\inf\{x:\Sigma(x)\ge u_0\}$. If $\omega(E)=0$, every output vanishes $\omega$-almost everywhere and $C_*=0$. Since $C_*>0$, we get $\omega(\{\Sigma=u_0\})=\omega(E)>0$. In particular $\Sigma$ takes the value $u_0$. Right continuity and monotonicity then give $\Sigma(x_0)=u_0$. Also $\sigma((x_0,x])=0$ when $\Sigma(x)=u_0$. For every $g$ we get $H(x)=H(x_0)$ for $\omega$-almost every $x\in E$, while $H=0$ outside $E$. Thus the left side of \eqref{eq:line} is $\omega(E)^{1/q}H(x_0)$, with $H(x_0)\le\|g\|_{L^p(\sigma)}u_0^{1/p'}$ and equality for $g=\mathbf 1_{(0,x_0]}$. Since $C_*<\infty$, we get $\omega(E)<\infty$ and $C_*^r=\omega(E)^du_0^b$. The measure $d(\Sigma^b)$ gives no mass to $\{x:\Sigma(x)=u_0,\,x>x_0\}$. For $y\in E$ with $y\le x_0$ we have $M(y)=\omega(E)$. For $\Sigma(y)>u_0$ we have $M(y)=0$. These facts give $\mathcal B^r=\omega(E)^d\Sigma(x_0)^b=C_*^r$.

\emph{Necessity.} Let $\nu$ be as in Lemma~\ref{lem:transport}. As in the proof of sufficiency, $C_*>0$ gives $\omega(E)>0$, that is $\nu\ne0$. Suppose that $\nu$ is not a multiple of a Dirac measure. Then its support contains two points $t_1<t_2$. Choose $0<a<t_1<u<v<t_2$. Then $m:=\nu([a,u])>0$ and $n:=\nu([v,\infty))>0$. Put
\[
x(a)=\inf\{x:\Sigma(x)\ge a\},\quad x(v)=\inf\{x:\Sigma(x)\ge v\},\quad A_1=\{x:a\le\Sigma(x)\le u\},\quad \xi=\sup A_1 .
\]
These are the quantiles of Section~\ref{sec:setting}. Then $\{\Sigma\ge v\}=[x(v),\infty)$, $n=M(x(v))$, $A_1\subset[x(a),x(v))$, $m\le M(x(a))$ and $x(a)\le\xi\le x(v)$. Both $m$ and $n$ are finite by the prefix bound.

Let $G_1\subset G_2\subset\cdots$ be finite sets containing $x(a)$, $\xi$ and $x(v)$, whose union is dense in $(0,\infty)$, is unbounded and contains every atom of $\omega$. By Lemma~\ref{lem:disc} the chains $\mathcal C_k=\mathcal C_{G_k}$ satisfy $C_*(\mathcal C_k)\le C_*$. For each $x$ the point $s_{G_k}^+(x)$ does not increase with $k$. It equals $x$ for large $k$ if $x$ belongs to some $G_k$. Otherwise it decreases to $x$. In the second case $x$ is not an atom of $\omega$. Then $M(s^+_{G_k}(x))\uparrow\omega((x,\infty))=M(x)$. Monotone convergence gives $\BT(\mathcal C_k)\uparrow\mathcal B$.

Fix $k$ and write $G_k=\{s_1<\dots<s_L\}$. Let $w$ be the first vertex of $\mathcal C_k$ with $\Sigma(w)\ge a$. A point $x\in A_1$ lies in a cell $[s_i,s_{i+1})$ with $s_i\ge x(a)$. Its mass is carried by a vertex $z=v_{i'}$ with $i'\le i$ and $\Sigma(z)=\Sigma(s_i)\ge a$. The grid point $s_{i'}$ of $z$ is at most $x$. In particular $z\ge w$. Call a vertex $y=v_i$ of $\mathcal C_k$ admissible if $s_i\le x(v)$ and $s_i>x$ for all $x\in A_1$. For admissible $y$ every vertex that carries mass of $A_1$ precedes $y$. Hence $w<y$ and $M(w)-M(y)\ge m$. Also $M(y)=M(s_i)\ge M(x(v))=n$ and $\Sigma(y)\le\Sigma(x(v))$. Theorem~\ref{thm:gap} on the finite chain $\mathcal C_k$, the monotonicity of $\kappa_{p,q}$ and of $z\mapsto\min(z^d,mz^{d-1})$ give
\[
C_*^r-\BT(\mathcal C_k)^r\ge\kappa_{p,q}\big(a/\Sigma(x(v))\big)\,\min(n^d,mn^{d-1})\sum_{y\text{ admissible}}\big(\Sigma(y)^b-\Sigma(y^-)^b\big).
\]
The indices $i$ with $\xi<s_i\le x(v)$ are admissible or lie outside $I$. If $\xi\notin A_1$, the index of $\xi$ is admissible or lies outside $I$ as well. If $\xi\in A_1$, the sum is at least $\Sigma(x(v))^b-\Sigma(\xi)^b$ with $\Sigma(\xi)\le u$. If $\xi\notin A_1$, it is at least $\Sigma(x(v))^b-\Sigma(s')^b$, where $s'$ is the grid point before $\xi$. Here $\Sigma(s')\le\sup_{x\in A_1}\Sigma(x)\le u$ because $A_1$ accumulates at $\xi$ from the left. In both cases the sum is at least $v^b-u^b$. The right side is bounded below by a positive number independent of $k$. Letting $k\to\infty$ gives $\mathcal B<C_*$.
\end{proof}

\subsection{Equality in the upper bound}
By (T1), $C_*=\Wf$ when $F$ takes one finite value on $\{\mu>0\}$. For $q=1$ we have $C_*=\Wf$ always \cite[Theorem 1.1]{Ka-tree}. For $q\ne1$ and $\Wf<\infty$ the sufficient condition is also necessary.

\begin{lemma}\label{lem:attain}
Let $0<q<p$ and $\Wf<\infty$ on a tree. Then there is $g\ge0$ with $\sum g^p\sigma=1$ and $\sum_x\mu(x)H(x)^q=C_*^q$.
\end{lemma}

\begin{proof}
Since $\Wf<\infty$, we have $\mu(T)<\infty$ and $F(x)<\infty$ when $\mu(x)>0$. For $A\subset\{\mu>0\}$, (T2) and H\"older's inequality with the exponents $p/q$ and $r/q$ give
\begin{equation}\label{eq:tail}
\sum_{x\in A}\mu(x)H(x)^q\le\Big(\sum_{x\in A}\mu F^{1-p}H^p\Big)^{q/p}\Big(\sum_{x\in A}\mu F^b\Big)^{q/r}\le\Big(\sum_yg^p\sigma\Big)^{q/p}\Big(\sum_{x\in A}\mu F^b\Big)^{q/r},
\end{equation}
where we wrote $\mu H^q=(\mu F^{1-p}H^p)^{q/p}(\mu F^b)^{q/r}$. Let $g_n$ have unit norm with $\sum\mu H_n^q\to C_*^q$. Since $g_n(y)\le\sigma(y)^{-1/p}$, a diagonal argument gives a subsequence with $g_n\to g$ pointwise. Fatou's lemma gives $\sum g^p\sigma\le1$. Since each $H_n(x)$ is a finite sum, $H_n\to H$ pointwise. By \eqref{eq:tail} the contribution of $\{\mu>0\}\setminus A$ is uniformly small when $A$ is a large finite set, because $\sum\mu F^b<\infty$. Hence $\sum\mu H^q=C_*^q$. Since $C_*\ge\clow\Wf>0$, we have $g\ne0$. Since $C_*^q=\sum\mu H^q\le C_*^q(\sum g^p\sigma)^{q/p}$ and $0<C_*<\infty$, we get $\sum g^p\sigma\ge1$. With $\sum g^p\sigma\le1$ this gives $\sum g^p\sigma=1$.
\end{proof}

\begin{theorem}\label{thm:Weq}
Let $0<q<p$, $q\ne1$ and $\Wf<\infty$ on a tree. Then $C_*=\Wf$ if and only if $F$ is constant on $\{\mu>0\}$.
\end{theorem}

\begin{proof}
Sufficiency is (T1). Let $C_*=\Wf$ and let $g$ be as in Lemma~\ref{lem:attain}. By \eqref{eq:tail} with $A=\{\mu>0\}$,
\[
\Wf^q=\sum\mu H^q\le\Big(\sum\mu F^{1-p}H^p\Big)^{q/p}\Wf^q\le\Big(\sum\mu\Gamma\Big)^{q/p}\Wf^q\le\Wf^q,
\]
where the middle step is (T2) termwise and the last step is (T3) as in \cite[proof of Lemma 1.2]{Ka-tree}. All inequalities are equalities. First, $\mu(x)F(x)^{1-p}H(x)^p=\mu(x)\Gamma(x)$ for every $x$. In other words, H\"older's inequality in (T2) is an equality on each charged path. There it is applied to the vectors $(g\sigma^{1/p}M^{-1/p})$ and $(\sigma^{1/p'}M^{1/p})$ on $P(x)$. The second one is nonzero. Equality forces $g^p\sigma/M=z_x^p\sigma M^{p'-1}$ on $P(x)$, that is $g=z_xM^\theta$ on $P(x)$ with $z_x\ge0$. Since all charged paths contain $o$, the number $z_x=g(o)/M(o)^\theta=:z$ does not depend on $x$. Then $H=zF$ on $\{\mu>0\}$, with $z>0$ because $\sum\mu H^q=C_*^q>0$. Second, equality in H\"older's inequality with the exponents $p/q$ and $r/q$ forces $\mu F^{1-p}H^p=c_0\,\mu F^b$ for a constant $c_0$. This reads $z^pF=c_0F^b$ on $\{\mu>0\}$. Since $b\ne1$ for $q\ne1$, $F$ is constant there.
\end{proof}

The argument is the equality case of H\"older's inequality. Sinnamon \cite[Theorem 2.3 and Corollary 2.6]{Si02} used the same mechanism to show that, for $1<q<p$, the extremals in his weighted form of Schur's lemma are the multiples of the test function. Theorem~\ref{thm:Weq} is stated in terms of the Wolff potential and also covers $0<q<1$. For $p=q$ the potential of an equilibrium measure on the tree boundary equals one almost everywhere with respect to that measure \cite{AL23}, which is an analogue of the condition in Theorem~\ref{thm:Weq}.

\begin{theorem}\label{thm:Weqline}
Let $0<q<p$ with $q\ne1$. Let $\sigma,\omega$ be as in \eqref{eq:line} with $0<\Wf<\infty$. Then $C_*=\Wf$ if and only if $F$ is constant $\omega$-almost everywhere on $E$. The set $E$ cannot be replaced by $(0,\infty)$.
\end{theorem}

\begin{proof}
Let $G_0=\{x:M(x)>0,\ 0<F(x)<\infty\}$. The set $\{M=0\}$ is a terminal interval of $\omega$-measure zero. The set $\{F=\infty\}$ is $\omega$-null because $\Wf<\infty$. If $M(x)>0$ and $x\in E$, then $F(x)\ge M(x)^\theta\Sigma(x)>0$. These three facts give $\omega(E\setminus G_0)=0$. Outside $E$ we have $H=0$ and $F=0$. For $x\in G_0$ the H\"older argument of (T2) gives $H(x)\le\Gamma(x)^{1/p}F(x)^{1/p'}$ with $\Gamma(x)=\int_{(0,x]}g^pM^{-1}d\sigma$. Tonelli's theorem gives $\int_{G_0}\Gamma\,d\omega\le\int g^p\,d\sigma$ \cite[proof of Corollary 5.3]{Ka-tree}. With these facts \eqref{eq:tail} holds for Borel sets $A\subset G_0$ with integrals in place of sums.

\emph{Attainment.} Let $g_n\ge0$ have unit norm in $L^p(\sigma)$ with $\int H_n^q\,d\omega\to C_*^q$. By reflexivity a subsequence converges weakly to some $g\ge0$ with norm at most one. Since $\mathbf 1_{(0,x]}\in L^{p'}(\sigma)$, we get $H_n(x)\to H(x)$ for every $x$. Let $A_j=\{x\in G_0:x\le j,\ F(x)\ge1/j\}$. Then $\omega(A_j)\le j^b\Wf^r$ and $H_n\le\Sigma(j)^{1/p'}$ on $A_j$. Dominated convergence applies on $A_j$. The sets $G_0\setminus A_j$ decrease to the empty set. By dominated convergence $\int_{G_0\setminus A_j}F^bd\omega\to0$. By \eqref{eq:tail} their contribution is uniformly small. As in Lemma~\ref{lem:attain}, $g$ is a maximizer of unit norm.

\emph{Necessity.} Let $C_*=\Wf$. As in the proof of Theorem~\ref{thm:Weq}, all inequalities in the chain are equalities. In particular there is an $\omega$-null set $N_0$ such that, for $x\in G_0\setminus N_0$, H\"older's inequality on $(0,x]$ is an equality. Since $\int_{(0,x]}M^{p'/p}d\sigma=F(x)\in(0,\infty)$, this gives $g=z_xM^\theta$ $\sigma$-almost everywhere on $(0,x]$. Let $x<x'$ in $G_0\setminus N_0$. On $(0,x]$ we have $0<M^\theta<\infty$ $\sigma$-almost everywhere. Also $\sigma((0,x])=\Sigma(x)>0$. Comparing the two representations on $(0,x]$ gives $z_x=z_{x'}$. Thus $H=zF$ on $G_0\setminus N_0$ with $z>0$. The final H\"older step gives $z^pF=c_0F^b$ $\omega$-almost everywhere on $G_0$. Since $b\ne1$ and $\omega(E\setminus G_0)=0$, $F$ is constant $\omega$-almost everywhere on $E$.

\emph{Sufficiency.} Let $F=w$ $\omega$-almost everywhere on $E$. Then $0<w<\infty$ because $0<\Wf<\infty$. The identity $\Wf^r=w^b\omega(E)$ gives $\omega(E)<\infty$. For $y\in E$ the inclusion $[y,\infty)\subset E$ gives $M(y)\le\omega(E)$. Let $g=M^\theta$ on $E$ and $g=0$ elsewhere. Since $\sigma$ vanishes outside $E$, $H=F$ on $E$. By Tonelli's theorem $\int g^p\,d\sigma=\int_EM^\theta(y)\,\omega([y,\infty))\,d\sigma(y)=\int F\,d\omega=w\,\omega(E)$. The quotient of the two sides of \eqref{eq:line} is $w^q\omega(E)/(w\,\omega(E))^{q/p}$ raised to $1/q$, which is $w^{1/p'}\omega(E)^{1/r}=\Wf$. With $C_*\le\Wf$ this gives $C_*=\Wf$.

\emph{Example.} Let $\sigma=\delta_2$ and $\omega=\delta_1+\delta_2$. Then $E=[2,\infty)$, $F(1)=0$ and $F(2)=M(2)^\theta=1$. Also $\Wf=1$. Since only $H(2)=g(2)$ matters, $C_*=1$. Thus $C_*=\Wf$ while $F$ is not constant $\omega$-almost everywhere on $(0,\infty)$.
\end{proof}

\subsection{Equality below one}
For $0<q<1$ the comparison of $\BT$ with $C_*$ is reversed. On trees $C_*\le\Wf\le\BT$ by (T1) and \cite[Section 6.1]{Ka-tree}. On the half-line $C_*\le\Wf\le\mathcal B$ by \cite[Corollary 5.3]{Ka-tree} and Proposition~\ref{prop:WAq1}. We show that the equality cases are those of Corollary~\ref{cor:rigid} and Theorem~\ref{thm:lineeq}.

\begin{proposition}\label{prop:rigidq1}
Let $1<p<\infty$, $0<q<1$ and $C_*<\infty$ on a tree. Remove the vertices with $M=0$. Put $F(o^-)=0$, $L_y=F(y^-)M(y)^{-\theta}$ and $\Delta_y(t)=(t+\sigma(y))^b-t^b$. Then $L_y\ge\Sigma(y^-)$ and
\[
\BT^r-C_*^r\ge\BT^r-\Wf^r=\sum_yM(y)^d\big(\Delta_y(\Sigma(y^-))-\Delta_y(L_y)\big)\ge0 .
\]
In particular $\BT=C_*$ if and only if $\mu$ is a point mass.
\end{proposition}

\begin{proof}
The prefix bound at $o$ gives $\mu(T)<\infty$. By (T1), $\Wf\le C_*/\clow<\infty$. Since $F(y)=F(y^-)+\sigma(y)M(y)^\theta$ and $1+\theta b=d$, we have $M(y)(F(y)^b-F(y^-)^b)=M(y)^d\Delta_y(L_y)$. The sum of $F(y)^b-F(y^-)^b$ over $y\in P(x)$ is $F(x)^b$. With (T3) this gives $\Wf^r=\sum_yM(y)^d\Delta_y(L_y)$. By definition $\BT^r=\sum_yM(y)^d\Delta_y(\Sigma(y^-))$. Since $M(w)\ge M(y)$ for $w<y$, we have $L_y=\sum_{w<y}\sigma(w)(M(w)/M(y))^\theta\ge\Sigma(y^-)$. For $0<b<1$ the function $\Delta_y$ is strictly decreasing on $[0,\infty)$. Every term is nonnegative. As $\Wf<\infty$, the two series can be subtracted termwise. With $C_*\le\Wf$ this proves the display.

For $\mu=c\,\delta_x$ only the chain $P(x)$ matters. Both $C_*^r$ and $\BT^r$ then equal $c^d\Sigma(x)^b$, as noted before Proposition~\ref{prop:revK}. Now let $x_1\ne x_2$ carry mass and choose $v$ and $y$ as in the proof of Corollary~\ref{cor:rigid}. Then $M(v)\ge M(y)+\mu(x_2)>M(y)$. Since $\sigma(v)>0$, this gives $L_y>\Sigma(y^-)$. The term of $y$ is then positive, which gives $\BT>\Wf\ge C_*$.
\end{proof}

Since $L_y-\Sigma(y^-)=\sum_{w<y}\sigma(w)\big((M(w)/M(y))^\theta-1\big)$, the display is an explicit gap.

\begin{theorem}\label{thm:lineeqq1}
Let $1<p<\infty$ and $0<q<1$. Let $\sigma,\omega$ be as in \eqref{eq:line} with $0<C_*<\infty$. Then each of the identities $C_*=\mathcal B$ and $\Wf=\mathcal B$ holds if and only if there is $u_0>0$ with $\Sigma(x)=u_0$ for $\omega$-almost every $x\in E$.
\end{theorem}

\begin{proof}
By \cite[Corollary 5.3]{Ka-tree}, Proposition~\ref{prop:WAq1} and Theorem~\ref{thm:BC} we have $C_*\le\Wf\le\mathcal B\le K_{p,q}C_*$. All three functionals are positive and finite. This chain shows that $C_*=\mathcal B$ implies $\Wf=\mathcal B$. The sufficiency part of the proof of Theorem~\ref{thm:lineeq} does not use $q>1$. It shows that the condition on $\Sigma$ implies $C_*=\mathcal B$. Now let $\Wf=\mathcal B$. Lemma~\ref{lem:moment} gives $\mathbb E_\pi Z^{b-1}=1$. Since $Z\ge1$ and $b<1$, we get $Z=1$ $\pi$-almost everywhere. The measure $\pi$ and the Lebesgue measure on $I_+$ have the same null sets. Thus $P(u)=uf(u)$ for almost every $u\in I_+$. As $f$ is nonincreasing, $P(u)=uf(u)$ forces $f=f(u)$ almost everywhere on $(0,u)$. Comparing two such $u$ gives a constant $c>0$ with $f=c$ almost everywhere on $I_+$. Let $a=\sup I_+$. If $a=\infty$, then \eqref{eq:flatB} gives $\mathcal B^r\ge bc^\ell\int_0^\infty u^{b-1}du=\infty$, which is impossible. Let $\nu$ be the image of $\omega$ restricted to $E$ under $\Sigma$. It is carried by $(0,S_\sigma]$. Since $\{\Sigma\ge u\}=[x(u),\infty)$, we have $\nu([u,\infty))=M(x(u))=f(u)^{p-1}$ for $0<u<S_\sigma$. This equals $c^{p-1}$ for almost every $u\in(0,a)$ and $0$ for almost every $u\in(a,S_\sigma)$. The function $u\mapsto\nu([u,\infty))$ is nonincreasing and left continuous. It follows that $\nu=c^{p-1}\delta_a$, which is the condition with $u_0=a$.\looseness=-1
\end{proof}

\subsection{Quantitative forms}\label{sec:quant}
The equality cases above come with explicit lower bounds for the deficits. First let $1<q<p$. For probability measures $\zeta,\eta$ on a tree and weights $c_y>0$, $y\ne o$, put
\[
\mathrm{dist}_c(\zeta,\eta)=\Big(\sum_{y\ne o}c_y\big|\zeta(S(y))-\eta(S(y))\big|^d\Big)^{1/d}\in[0,\infty].
\]
On a finite tree whose edge from $y^-$ to $y$ has length $c_y$ this is the Sobolev transport distance of order $d$ \cite[Corollary 3.6]{LNPN22}. Minkowski's inequality shows that $\mathrm{dist}_c$ satisfies the triangle inequality. It separates probability measures, because $\zeta(\{y\})=\zeta(S(y))-\sum_{z\in\ch(y)}\zeta(S(z))$ and $\zeta(S(o))=1$.

\begin{corollary}\label{cor:dist}
Let $1<q<p$ and $C_*<\infty$ on a tree. Put $m=\mu(T)$ and
\[
c_y=\kappa_{p,q}\big(\Sigma(o)/\Sigma(y)\big)\big(\Sigma(y)^b-\Sigma(y^-)^b\big)\qquad(y\ne o).
\]
Then the minimum below is attained and
\[
C_*^r-\BT^r\ge m^d\min_{x\in T}\mathrm{dist}_c(\mu/m,\delta_x)^d .
\]
\end{corollary}

\begin{proof}
The prefix bound at $o$ gives $0<m<\infty$. Put $t_y=M(y)/m$. Let $Y$ be a finite set of vertices $y\ne o$ with $0<t_y<1$ and let $w_y=o$ for $y\in Y$. Then $m_y=m(1-t_y)>0$. Theorem~\ref{thm:gap} and $t^{d-1}\ge\min(t,1-t)^{d-1}$ give
\[
C_*^r-\BT^r\ge m^d\sum_{y\in Y}c_y\min\big(t_y^d,(1-t_y)t_y^{d-1}\big)\ge m^d\sum_{y\in Y}c_y\min(t_y,1-t_y)^d .
\]
Letting $Y$ increase gives the same bound with the sum over all $y\ne o$, since the terms with $t_y\in\{0,1\}$ vanish. Let $V=\{y:t_y>1/2\}$. Two incomparable vertices have disjoint sets $S(y)$. Hence $V$ is totally ordered. It contains $o$ and the ancestors of its elements. Along an infinite ray the sets $S(y)$ decrease to the empty set and $t_y\to0$. It follows that $V=P(x)$ for a vertex $x$. For $y\ne o$ the number $|t_y-\delta_x(S(y))|$ equals $1-t_y$ if $y\le x$ and $t_y$ otherwise. In both cases it equals $\min(t_y,1-t_y)$. For every vertex $x'$ the terms of $\mathrm{dist}_c(\mu/m,\delta_{x'})^d$ are at least $c_y\min(t_y,1-t_y)^d$. This proves the claim, with the minimum attained at $x$.
\end{proof}

Since $c_y>0$ for $y\ne o$, the right side vanishes only if $\mu$ is a point mass. Corollary~\ref{cor:dist} is a quantitative form of Corollary~\ref{cor:rigid}. On the half-line the jumps of $\Sigma$ can be removed by Lemma~\ref{lem:transport}. This gives a gap that depends only on the measure $\nu$ of that lemma.

\begin{corollary}\label{cor:linegap}
Let $1<q<p$ and let $\sigma,\omega$ be as in \eqref{eq:line} with $C_*<\infty$. Let $\nu$ be as in Lemma~\ref{lem:transport}. For $0<a<u<v$ put $m=\nu([a,u])$ and $n=\nu([v,\infty))$. Then
\[
C_*^r-\mathcal B^r\ge\kappa_{p,q}(a/v)\min\big(n^d,mn^{d-1}\big)\big(v^b-u^b\big).
\]
\end{corollary}

\begin{proof}
Since $\mathcal B\le C_*$, there is nothing to prove if $mn=0$. Let $mn>0$. Then $C_*>0$. Also $v\le S_\sigma$, because $\nu$ is carried by $(0,S_\sigma]$. Replace $\sigma$ by the Lebesgue measure on $(0,S_\sigma)$ and $\omega$ by $\nu$. By Lemma~\ref{lem:transport}(3) the least constant does not change. By \eqref{eq:flatB} and $\nu([u,\infty))=M(x(u))$ the functional $\mathcal B$ does not change either. For the new pair, $\Sigma(u)=\min(u,S_\sigma)$, the image of the output under $\Sigma$ is again $\nu$ and the quantile of $v$ is $v$. The proof of necessity in Theorem~\ref{thm:lineeq} uses only $0<a<u<v$, $m>0$, $n>0$ and $0<C_*<\infty$. For the new pair its last display holds with $\Sigma(x(v))=v$. Letting $k\to\infty$ there gives the claim.
\end{proof}

If $mn>0$, the proof of Theorem~\ref{thm:lineeq} for the original pair gives the same bound with the possibly smaller factor $\kappa_{p,q}(a/\Sigma(x(v)))$, since $\kappa_{p,q}$ is nondecreasing and $\Sigma(x(v))\ge v$.

For $0<q<1$ and $C_*<\infty$ the identity $C_*=\Wf$ fails by an explicit amount when $F$ is not constant on $\{\mu>0\}$. For a vertex $y$ put $G(y)=\sum_{x\ge y}\mu(x)F(x)^{(b-1)/p'}$ and
\[
\mathcal D=b\sum_y\sigma(y)\Big(M(y)^\theta\sum_{x\ge y}\mu(x)F(x)^{b-1}-G(y)^{p'}\Big).
\]

\begin{proposition}\label{prop:Jensen}
Let $1<p<\infty$, $0<q<1$ and $C_*<\infty$ on a tree. Remove the vertices with $M=0$. Then every term of $\mathcal D$ is nonnegative and
\[
C_*^r\le\Wf^r-\mathcal D .
\]
The quantity $\mathcal D$ is positive if and only if $F$ is not constant on $\{\mu>0\}$.
\end{proposition}

\begin{proof}
By (T1), $\Wf\le C_*/\clow<\infty$. Every $x$ satisfies $F(x)\ge\sigma(o)\mu(T)^\theta>0$. H\"older's inequality with the exponents $p$ and $p'$ gives $G(y)\le M(y)^{1/p}\big(\sum_{x\ge y}\mu(x)F(x)^{b-1}\big)^{1/p'}$. Since $p'/p=\theta$, this is the nonnegativity. For $a>0$ and $t\ge0$ concavity gives $t^q\le qa^{q-1}t+(1-q)a^q$. Take $a=F(x)^{b/q}$ at a charged vertex $x$. Since $b(q-1)/q=(b-1)/p'$, every $g\ge0$ satisfies
\[
\sum_x\mu(x)H(x)^q\le(1-q)\Wf^r+q\sum_x\mu(x)F(x)^{(b-1)/p'}H(x)=(1-q)\Wf^r+q\sum_yg(y)\sigma(y)G(y),
\]
where the last step uses Tonelli's theorem. We insert this bound into \eqref{eq:var}. Since $dq=ep=r$, the maximum of $rG(y)s-es^p$ over $s\ge0$ is $(r-e)G(y)^{p'}=bG(y)^{p'}$. This gives
\[
C_*^r\le d(1-q)\Wf^r+b\sum_y\sigma(y)G(y)^{p'} .
\]
By Tonelli's theorem
\[
\Wf^r=\sum_x\mu(x)F(x)^{b-1}\sum_{y\in P(x)}\sigma(y)M(y)^\theta=\sum_y\sigma(y)M(y)^\theta\sum_{x\ge y}\mu(x)F(x)^{b-1}.
\]
All these series are finite. Since $d(1-q)+b=1$, we obtain $C_*^r\le\Wf^r-\mathcal D$. At $y=o$ the H\"older step is an equality only if $F^{b-1}$ is constant on $\{\mu>0\}$. As $b\ne1$ and $\sigma(o)>0$, the term of $o$ is positive when $F$ is not constant there. If $F$ is constant there, every H\"older step is an equality and $\mathcal D=0$.\looseness=-1
\end{proof}

With Proposition~\ref{prop:rigidq1} we get $\BT^r-C_*^r\ge(\BT^r-\Wf^r)+\mathcal D$, a sum of two explicit terms. Proposition~\ref{prop:Jensen} is a quantitative form of Theorem~\ref{thm:Weq} for $q<1$.

For both ranges of $q$ the deficit $1-(C_*/\Wf)^q$ is bounded from below by the oscillation of $F$, weighted by the overlap of the paths. For charged vertices $x,z$ let $x\wedge z$ be the last common vertex of $P(x)$ and $P(z)$. Put
\[
\varpi(x)=\frac{\mu(x)F(x)^b}{\Wf^r},\qquad J(x,z)=\frac{F(x\wedge z)}{\max(F(x),F(z))}.
\]
For $0<\Wf<\infty$, $\varpi$ is a probability measure on $\{\mu>0\}$ and $0<J\le1$.

\begin{proposition}\label{prop:stab}
Let $1<p<\infty$, $0<q<p$, $q\ne1$ and $0<\Wf<\infty$ on a tree. Put $k=\max(1,q)$ and $c=\min(k/p,1-k/p)$. Then
\[
1-\Big(\frac{C_*}{\Wf}\Big)^q\ge\frac{c\min(1,q)}2\sum_{x,z}J(x,z)\Big[1-\operatorname{sech}\Big(\frac{b-1}2\log\frac{F(x)}{F(z)}\Big)\Big]\varpi(x)\varpi(z).
\]
\end{proposition}

\begin{proof}
Remove the vertices with $M=0$. Since $\Wf<\infty$, we have $\mu(T)<\infty$ and $0<F(x)<\infty$ when $\mu(x)>0$. Recall $a_y=\sigma(y)M(y)^\theta$. On the pairs $(x,y)$ with $\mu(x)>0$ and $y\in P(x)$ let $\Pi$ be the probability measure $\Pi(x,y)=\varpi(x)a_y/F(x)$. For $g\ge0$ with $\sum g^p\sigma=1$ put
\[
U(x,y)=\Wf^{r/p}g(y)M(y)^{-\theta}F(x)^{(1-b)/p}.
\]
Since $\theta(1-p)=-1$, (T3) gives $\mathbb E_\Pi U^p=\sum_x\mu(x)\sum_{y\in P(x)}g(y)^p\sigma(y)/M(y)=1$. Let $\bar U(x)=\sum_{y\in P(x)}U(x,y)a_y/F(x)$ be the mean of $U$ given $x$. Then $\bar U(x)=\Wf^{r/p}F(x)^{(1-b)/p-1}H(x)$. Since $b(1-q/p)=q/p'$ and $r(1-q/p)=q$, we get
\[
\sum_x\varpi(x)\bar U(x)^q=\Wf^{-q}\sum_x\mu(x)H(x)^q .
\]
Let $\alpha=k/p\in(0,1)$. We claim $t^\alpha\le1-\alpha+\alpha t-c(1-\sqrt t)^2$ for $t\ge0$. If $\alpha\le1/2$, the weighted inequality of arithmetic and geometric means gives $t^\alpha\le(1-2\alpha)+2\alpha\sqrt t$, which is the claim with $c=\alpha$. If $\alpha\ge1/2$, it gives $t^\alpha\le(2-2\alpha)\sqrt t+(2\alpha-1)t$, which is the claim with $c=1-\alpha$. With $t=U^p$ we get $\mathbb E_\Pi U^k\le1-c\,\mathbb E_\Pi(1-U^{p/2})^2$. For $q>1$ Jensen's inequality on each path gives $\sum_x\varpi(x)\bar U(x)^q\le\mathbb E_\Pi U^q$. For $q<1$ Jensen's inequality gives $\sum_x\varpi(x)\bar U(x)^q\le s^q$ with $s=\mathbb E_\Pi U\le1$. Also $s^q\le1-q(1-s)$. In both cases
\[
1-\Wf^{-q}\sum_x\mu(x)H(x)^q\ge c\min(1,q)\,\mathbb E_\Pi\big(1-U^{p/2}\big)^2 .
\]
Write $U(x,y)^{p/2}=\phi(y)A(x)$ with $A(x)=F(x)^{(1-b)/2}$, where $\phi$ does not depend on $x$. For charged $x,z$ the vertices $y\le x\wedge z$ lie on both paths. For these $y$ both $a_y/F(x)$ and $a_y/F(z)$ are at least $a_y/\max(F(x),F(z))$. Since $\sum\varpi=1$, symmetrization gives
\[
\mathbb E_\Pi\big(1-U^{p/2}\big)^2\ge\frac12\sum_{x,z}\varpi(x)\varpi(z)\sum_{y\le x\wedge z}\frac{a_y\big[(1-\phi(y)A(x))^2+(1-\phi(y)A(z))^2\big]}{\max(F(x),F(z))}.
\]
For $A,A'>0$ the minimum of $(1-sA)^2+(1-sA')^2$ over real $s$ is $(A-A')^2/(A^2+A'^2)=1-\operatorname{sech}\log(A/A')$. With $\log(A(x)/A(z))=\frac{1-b}2\log(F(x)/F(z))$ and $\sum_{y\le x\wedge z}a_y=F(x\wedge z)$ we obtain a lower bound that does not depend on $g$. Taking the supremum over $g$ proves the proposition.
\end{proof}

If $C_*=\Wf$, every bracket in Proposition~\ref{prop:stab} vanishes, because $J>0$. Since $b\ne1$, $F$ is then constant on $\{\mu>0\}$. This recovers the necessity in Theorem~\ref{thm:Weq}.

\begin{remark}\label{rem:star}
The factor $J$ cannot be omitted. More precisely, no lower bound for the deficit that depends only on the law of $F$ under $\varpi$, such as a multiple of its variance, is positive for every nondegenerate law. Let $T$ be the star with root $o$ and two leaves $x_1,x_2$, with $\mu(o)=0$, $\mu(x_1)=\mu(x_2)=1$, $\sigma(o)=\varepsilon$ and $\sigma(x_i)=i-2^\theta\varepsilon$ for small $\varepsilon>0$. Then $F(x_i)=i$ and $\Wf^r=1+2^b$ for every $\varepsilon$. Inputs with $g(o)=0$ give $H(x_i)=g(x_i)\sigma(x_i)$. H\"older's inequality with the exponents $p/q$ and $r/q$, with equality for $g(x_i)^p\sigma(x_i)$ proportional to $\sigma(x_i)^b$, gives $C_*^r\ge\sigma(x_1)^b+\sigma(x_2)^b$. As $\varepsilon\to0$, $C_*/\Wf\to1$, while the law of $F$ under $\varpi$ does not change. Here $J(x_1,x_2)=2^{\theta-1}\varepsilon$ tends to $0$.
\end{remark}

\begin{remark}\label{rem:quadorder}
The quadratic dependence on $\log(F(x)/F(z))$ in Proposition~\ref{prop:stab} cannot be replaced by a lower power, even on chains. Let $0<\varepsilon\le1$ and let $T$ be the chain $v_1<v_2$ with $\mu(v_1)=\mu(v_2)=1$, $\sigma(v_1)=1$ and $\sigma(v_2)=\varepsilon$. Then $F(v_1)=2^\theta$, $F(v_2)=2^\theta+\varepsilon$ and $J(v_1,v_2)=F(v_1)/F(v_2)\ge1/2$. The weights $\varpi(v_1)$ and $\varpi(v_2)$ are bounded below by a positive number independent of $\varepsilon$. The input $g=M^\theta$ gives $H=F$. Since $M(y)^{\theta p}\sigma(y)=M(y)a_y$, (T3) shows that its cost is $\sum_x\mu(x)F(x)$. With
\[
\phi(\varepsilon)=\frac1q\log\sum_x\mu(x)F(x)^q-\frac1p\log\sum_x\mu(x)F(x)-\frac1r\log\sum_x\mu(x)F(x)^b
\]
the test gives $\log(C_*/\Wf)\ge\phi(\varepsilon)$. At $\varepsilon=0$ the two values of $F$ agree. The relations $1/q-1/p-1/r=0$ and $1-1/p-b/r=0$ give $\phi(0)=0$. The derivative of $\phi$ at $0$ equals $(1-1/p-b/r)/(2F(v_1))=0$. Since $\phi$ is smooth on $[0,1]$, Taylor's formula, $1-e^y\le-y$ and $C_*\le\Wf$ give $0\le1-(C_*/\Wf)^q\le-q\phi(\varepsilon)\le c_0\varepsilon^2$, where $c_0$ does not depend on $\varepsilon$. Here $\log(F(v_2)/F(v_1))\ge\varepsilon/(2^\theta+1)$. For $0<\alpha<2$ an inequality of the type of Proposition~\ref{prop:stab} with $|\log(F(x)/F(z))|^\alpha$ in place of the bracket fails for small $\varepsilon$, whatever the positive constant.
\end{remark}

\begin{remark*}
The test function of \cite[proof of Theorem 1.1(2)]{Ka-tree} gives a quantitative form of the strict lower bound in (T1). Let $q\ne1$ and $\Wf<\infty$. Remove the vertices with $M=0$. Put $F(o^-)=0$ and $\alpha=(q-1)/(p-q)$. Then $p\alpha+1=q(\alpha+1)=b$. Let $\tau_y$ be the mean of $t^\alpha$ over $I_y=[F(y^-),F(y)]$ and put
\[
R=\sum_yM(y)\Big(\int_{I_y}t^{p\alpha}\,dt-|I_y|\,\tau_y^p\Big).
\]
Since $\alpha\ne0$ and $|I_y|=a_y>0$, Jensen's inequality makes each term of $R$ positive. The input $g(y)=M(y)^\theta\tau_y$ gives $H(x)=F(x)^{\alpha+1}/(\alpha+1)$. As $M(y)^{\theta p}\sigma(y)=M(y)a_y$, (T3) shows that its cost is $\Wf^r/b-R>0$. With $b^{1/p}/(1+\alpha)=\clow$ the test gives
\[
C_*\ge\clow\Wf\big(1-bR/\Wf^r\big)^{-1/p}.
\]
The term of $o$ alone gives $R\ge M(o)F(o)^b\big(1/b-(1+\alpha)^{-p}\big)>0$.
\end{remark*}

For $0<q<1$ Proposition~\ref{prop:rigidq1} and Theorem~\ref{thm:lineeqq1} have quantitative forms of the same type as Corollaries~\ref{cor:dist} and \ref{cor:linegap}.

\begin{corollary}\label{cor:distq1}
Let $1<p<\infty$, $0<q<1$ and $C_*<\infty$ on a tree. Remove the vertices with $M=0$. Put $m=\mu(T)$ and $R=\sigma(o)(2^\theta-1)$. Let $\Delta_y$ be as in Proposition~\ref{prop:rigidq1}. For $y\ne o$ put $s_y=\Sigma(y^-)$ and
\[
\hat c_y=\frac12\min\big\{\Delta_y(s_y)-\Delta_y(s_y+R),\ \sigma(o)\theta\,|\Delta_y'(s_y+R)|\big\}.
\]
Then $\hat c_y>0$, the minimum below is attained and
\[
\BT^r-C_*^r\ge m^d\min_{x\in T}\mathrm{dist}_{\hat c}(\mu/m,\delta_x)^d .
\]
\end{corollary}

\begin{proof}
The prefix bound at $o$ gives $0<m<\infty$. Since $0<b<1$, the function $\Delta_y$ is continuous on $[0,\infty)$, strictly decreasing and convex, with $\Delta_y'<0$ on $(0,\infty)$. This shows $\hat c_y>0$. Fix $y\ne o$ and put $t=M(y)/m$, $s=s_y$ and $D_y=\Delta_y(s)-\Delta_y(L_y)$. Since $M(w)\ge M(y)$ for $w<y$ and $M(o)=m$, we have $L_y\ge s+\delta$ with $\delta=\sigma(o)(t^{-\theta}-1)$. If $t\le1/2$, then $\delta\ge R$. As $\Delta_y$ is decreasing, $D_y\ge\Delta_y(s)-\Delta_y(s+R)\ge2\hat c_y$. If $t>1/2$, then $0\le\delta<R$. The convexity of $t^{-\theta}$ gives $\delta\ge\sigma(o)\theta(1-t)$. The function $-\Delta_y'$ is positive and decreasing on $(0,\infty)$. It follows that $D_y\ge\Delta_y(s)-\Delta_y(s+\delta)\ge\delta|\Delta_y'(s+R)|\ge2\hat c_y(1-t)$. For $t>1/2$ we also have $t^d>2^{-d}>(1-t)^{d-1}/2$. In both cases $M(y)^dD_y=m^dt^dD_y\ge m^d\hat c_y\min(t,1-t)^d$. Proposition~\ref{prop:rigidq1} now gives
\[
\BT^r-C_*^r\ge m^d\sum_{y\ne o}\hat c_y\min(t_y,1-t_y)^d,\qquad t_y=\frac{M(y)}m .
\]
The proof of Corollary~\ref{cor:dist} shows that the last sum is $\min_x\mathrm{dist}_{\hat c}(\mu/m,\delta_x)^d$. The minimum is attained at the last vertex of $\{y:t_y>1/2\}$.
\end{proof}

\begin{corollary}\label{cor:linegapq1}
Let $1<p<\infty$ and $0<q<1$. Let $\sigma,\omega$ be as in \eqref{eq:line} with $0<C_*<\infty$. Let $\nu$ be as in Lemma~\ref{lem:transport} and $m(t)=\nu([t,\infty))$. For $0<a<u_0<v$ put $m_0=\nu([a,u_0])$ and $n=m(v)$. If $m_0n>0$, then
\[
\mathcal B^r-C_*^r\ge n^d\big(v^b-u_0^b\big)\Big[1-\Big(1+\frac av\Big(\Big(1+\frac{m_0}{m(u_0)}\Big)^\theta-1\Big)\Big)^{b-1}\Big]>0.
\]
\end{corollary}

\begin{proof}
By the proof of Theorem~\ref{thm:lineeqq1}, $C_*$, $\Wf$ and $\mathcal B$ are positive and finite. Since $n>0$ and $\nu$ is carried by $(0,S_\sigma]$, we have $v\le S_\sigma$. Let $f$, $P$, $I_+$ and $Z$ be as in Section~\ref{sec:WB}. By Lemma~\ref{lem:transport}(3), $f(t)^{p-1}=m(t)$ for every $t\in(0,S_\sigma)$. Then $f^\ell=m^d$ and $P(t)=\int_0^tm^\theta\,ds$. The prefix bound gives $m(t)\le C_*^qt^{-q/p'}<\infty$ there, as in the proof of Proposition~\ref{prop:direct}. Lemma~\ref{lem:moment} and \eqref{eq:flatB} give
\[
\mathcal B^r-\Wf^r=b\int_{I_+}u^{b-1}m(u)^d\big(1-Z(u)^{b-1}\big)\,du ,
\]
where the integrand is nonnegative because $Z\ge1$ and $b<1$. Let $u_0<t<v$. Then $m(t)\ge n>0$, which gives $t\in I_+$. Also $m(t)\le m(u_0)$. For $0<s\le a$ the set $[s,\infty)$ contains the disjoint sets $[a,u_0]$ and $[t,\infty)$, which gives $m(s)\ge m(t)+m_0$. For $a<s<t$ we have $m(s)\ge m(t)$. Splitting the integral defining $P(t)$ at $a$ gives
\[
Z(t)=\frac{P(t)}{tm(t)^\theta}\ge1+\frac at\Big(\Big(1+\frac{m_0}{m(t)}\Big)^\theta-1\Big)\ge1+\frac av\Big(\Big(1+\frac{m_0}{m(u_0)}\Big)^\theta-1\Big)=:z_0 .
\]
Since $z_0>1$ and $b<1$, the integrand is at least $bu^{b-1}n^d(1-z_0^{b-1})>0$ on $(u_0,v)$. Integration over $(u_0,v)$ and $C_*\le\Wf$ prove the claim.
\end{proof}

\section{A sharp path estimate}\label{sec:path}

Let $\mu(T)<\infty$ and remove the vertices with $M=0$. For a vertex $i$ put $\beta_z=M(z)/M(i)$ for $z\in\ch(i)$ and
\[
\mathcal Q(i)=1-\sum_{z\in\ch(i)}\beta_z^d\in[0,1].
\]
For a charged vertex $x$ and $i\in P(x)$ with $i<x$ let $\beta_{ix}=\beta_z$, where $z$ is the child of $i$ on $P(x)$. Let $\beta_{xx}=0$. Put $\lambda_{ix}=1-\beta_{ix}^\theta$ and $t_i=M(i)^\theta\Sigma(i)$. Let $q\ne1$ and $h=b/(b-1)$. Define
\[
\Xi=\sup_{\mu(x)>0}\ \sum_{i\in P(x),\ \mathcal Q(i)>0}\big(1-\beta_{ix}^\theta\big)^h\mathcal Q(i)^{1-h}.
\]
If $x$ is a leaf, the term $i=x$ equals $1$. For $q>1$ every term with $i=x$ is at least $1$. On a finite tree the leaves carry mass, which gives $\Xi\ge1$. If $\mathcal Q(i)=0$, then $i$ carries no mass and has a child $z$ with $\beta_z=1$. Then $\beta_{ix}=1$ for every charged $x\ge i$. The quantity $\Xi$ depends only on how the mass splits at each vertex.

For $q>1$ the quantity $\Xi$ is infinite on every tree with an infinite path along which the mass does not vanish. Let $o=y_0<y_1<\cdots$ be an infinite path with $M(y_k)>0$ for all $k$. Then $\Xi=\infty$. Indeed, put $\beta_k=M(y_{k+1})/M(y_k)$. The sets $S(y_k)$ decrease to the empty set, which gives $\prod_{k<K}\beta_k=M(y_K)/M(o)\to0$. If $\beta_k<1/2$ for infinitely many $k$, then $\sum_k(1-\beta_k)=\infty$. Otherwise $-\log\beta_k\le2\log2\,(1-\beta_k)$ for large $k$. Since $\sum_k(-\log\beta_k)=\infty$, we get $\sum_k(1-\beta_k)=\infty$ in both cases. Let $\mathcal Q(i)>0$, let $z$ be a child of $i$ and put $\beta=\beta_z$. Then $\beta<1$, $\mathcal Q(i)\le1-\beta^d$ and $1-\beta^\theta\ge\min(1,\theta)(1-\beta)$. The function $(1-\beta^\theta)/(1-\beta^d)$ is continuous and positive on $[0,1)$ with limit $\theta/d$ at $1$. Let $c_1>0$ be its infimum. Since $h>1$, the term $(1-\beta^\theta)^h\mathcal Q(i)^{1-h}=(1-\beta^\theta)\big((1-\beta^\theta)/\mathcal Q(i)\big)^{h-1}$ is at least $c(1-\beta)$ with $c=\min(1,\theta)c_1^{h-1}$. For every $K$ there is a charged $x\ge y_K$. Its sum in the definition of $\Xi$ is at least $c\sum_{k<K}(1-\beta_k)$, since $\beta_k=1$ when $\mathcal Q(y_k)=0$. On such trees Theorem~\ref{thm:path}(1) gives no information.

\begin{theorem}\label{thm:path}
Let $1<p<\infty$, $0<q<p$, $q\ne1$ and $0<\mu(T)<\infty$.
\begin{enumerate}
\item If $q>1$, then $\Wf^r\le\Xi^{b-1}\BT^r$.
\item If $q<1$, then $\Wf^r\ge\Xi^{b-1}\BT^r$.
\item Let $D\ge2$ and $n\ge1$. Let $T$ be the full $D$-ary tree of depth $n$ and let $\mu$ be uniform on the $D^n$ leaves with total mass $1$. Put $\Lambda_D=1-D^{-\theta}$, $\mathcal Q_D=1-D^{1-d}$ and $\Sigma(i)=(\Lambda_D/\mathcal Q_D)^{1/(b-1)}M(i)^{-\theta}$ for $i$ not a leaf and $\Sigma(i)=M(i)^{-\theta}$ for a leaf. These values define admissible weights $\sigma>0$. Equality holds in (1) and (2), with $\Xi=1+n\Lambda_D^h\mathcal Q_D^{1-h}$.
\item Let $\Wf<\infty$. Equality holds in (1) or (2) if and only if $\Xi<\infty$ and every charged $x$ satisfies two conditions. The sum in the definition of $\Xi$ equals $\Xi$ at $x$. There is $A_x>0$ with $t_i=A_x(\lambda_{ix}/\mathcal Q(i))^{1/(b-1)}$ for all $i\in P(x)$ with $\mathcal Q(i)>0$.
\end{enumerate}
\end{theorem}

Theorem~\ref{thm:path} is a Wolff-type comparison on trees in which the constant is expressed through the splitting of the mass. For the discrete Wolff inequality on homogeneous trees with implicit constants, see \cite[Theorem 13 and Proposition 14]{ACLM23}. On a chain for $i<x$ we have $\beta_{ix}=M(i^+)/M(i)$, where $i^+$ is the successor of $i$. A chain with a single charge at its last vertex satisfies the conditions of (4) with $\Xi=1$. Insert a vertex without mass on an edge of a tree in (3) and split the weight of the lower endpoint between this vertex and that endpoint. This changes none of $\Wf$, $\BT$ and $\Xi$, which gives extremal trees that are not regular.

\begin{proof}
Summation by parts along $P(x)$ gives
\[
F(x)=\sum_{i\in P(x)}\big(\Sigma(i)-\Sigma(i^-)\big)M(i)^\theta=\sum_{i\in P(x)}\Sigma(i)\big(M(i)^\theta-M(i_x^+)^\theta\big)=\sum_{i\in P(x)}t_i\big(1-\beta_{ix}^\theta\big),
\]
where $i_x^+$ is the child of $i$ on $P(x)$ and $M(x_x^+)=0$. The terms with $\mathcal Q(i)=0$ vanish. We claim
\begin{equation}\label{eq:Bsplit}
\BT^r=\sum_iM(i)t_i^b\mathcal Q(i).
\end{equation}
Since $\theta b=d-1$, the right side is $\sum_i\Sigma(i)^b\big(M(i)^d-\sum_{z\in\ch(i)}M(z)^d\big)$, a sum of nonnegative terms because $d>1$. Write $\Sigma(i)^b=\sum_{w\le i}(\Sigma(w)^b-\Sigma(w^-)^b)$ and apply Tonelli's theorem. It remains to show $\sum_{i\ge w}\big(M(i)^d-\sum_{z\in\ch(i)}M(z)^d\big)=M(w)^d$. The partial sum over the vertices of $S(w)$ at distance at most $m$ from $w$ telescopes to $M(w)^d$ minus the sum of $M(z)^d$ over the vertices $z\in S(w)$ at distance $m+1$ from $w$. The latter is at most $\big(\sum_zM(z)\big)^d$, where $\sum_zM(z)$ is the mass of the part of $S(w)$ at distance at least $m+1$ from $w$. This mass tends to $0$, since $\mu(T)<\infty$. This proves \eqref{eq:Bsplit}.

Let $\mu(x)>0$ and let $P'(x)$ be the set of $i\in P(x)$ with $\mathcal Q(i)>0$. For $q>1$ we have $b>1$ and $h>1$. Write $t_i(1-\beta_{ix}^\theta)=\big(t_i\mathcal Q(i)^{1/b}\big)\big((1-\beta_{ix}^\theta)\mathcal Q(i)^{-1/b}\big)$ and apply H\"older's inequality with the exponents $b$ and $h$. Since $-h/b=1-h$, this gives
\[
F(x)^b\le\Big(\sum_{i\in P'(x)}t_i^b\mathcal Q(i)\Big)\Big(\sum_{i\in P'(x)}(1-\beta_{ix}^\theta)^h\mathcal Q(i)^{1-h}\Big)^{b-1}\le\Xi^{b-1}\sum_{i\in P(x)}t_i^b\mathcal Q(i).
\]
For $q<1$ we have $0<b<1$ and $h<0$. All terms are positive. The reverse H\"older inequality gives the same display with both inequalities reversed, because $b-1<0$. Multiplying by $\mu(x)$, summing over $x$ and using (T3) and \eqref{eq:Bsplit} proves (1) and (2).

For (3) let $i$ be a vertex at level $l<n$. Then $M(i)=D^{-l}$, $\beta_z=1/D$ for its $D$ children and $\mathcal Q(i)=\mathcal Q_D$. At a leaf $\mathcal Q=1$ and $t=1$. Since $d-1=\theta b$, we have $\Lambda_D<\mathcal Q_D$ if $b>1$ and $\Lambda_D>\mathcal Q_D$ if $b<1$. In both cases $(\Lambda_D/\mathcal Q_D)^{1/(b-1)}<1$. Hence $\Sigma(i)=t_iD^{\theta l}$ increases strictly along each path, also at the last step, where $\Sigma$ passes from $(\Lambda_D/\mathcal Q_D)^{1/(b-1)}D^{\theta(n-1)}$ to $D^{\theta n}$. This gives $\sigma=\Sigma(i)-\Sigma(i^-)>0$. Equality in H\"older's inequality holds when $t_i^b\mathcal Q(i)$ is proportional to $(1-\beta_{ix}^\theta)^h\mathcal Q(i)^{1-h}$ along the path, that is when $t_i=\big((1-\beta_{ix}^\theta)/\mathcal Q(i)\big)^{1/(b-1)}$ up to a common factor. This holds with factor $1$, since $1-\beta_{ix}^\theta=\Lambda_D$ at the levels $l<n$ and $1-\beta_{xx}^\theta=1=\mathcal Q(x)$ at the leaf. All leaves give the same sum, which is $1+n\Lambda_D^h\mathcal Q_D^{1-h}$.

(4) For a charged $x$ put $\Xi_x=\sum_{i\in P'(x)}\lambda_{ix}^h\mathcal Q(i)^{1-h}$. If $\mathcal Q(i)>0$, then $\beta_{ix}<1$ and $\lambda_{ix}>0$. Also $\mathcal Q(x)>0$, because $\mu(x)>0$. If $\Xi=\infty$, the right side of (1) is infinite and the right side of (2) vanishes, while $0<\Wf<\infty$. Let $\Xi<\infty$. Then $\BT<\infty$, by (T5) and (T1) when $q>1$ and by (2) when $q<1$. All series in the proof of (1) and (2) are finite. Equality holds if and only if the two inequalities in the display are equalities for every charged $x$. The second one is an equality if and only if $\Xi_x=\Xi$. The first one is H\"older's inequality, or its reverse, for positive vectors on $P'(x)$. It is an equality if and only if $t_i^b\mathcal Q(i)$ is proportional to $\lambda_{ix}^h\mathcal Q(i)^{1-h}$ on $P'(x)$. Since $h/b=1/(b-1)$, this is the second condition.
\end{proof}

\begin{corollary}\label{cor:depth}
Let $1<p<\infty$, $0<q<p$, $q\ne1$ and $0<\mu(T)<\infty$.
\begin{enumerate}
\item If $q>1$, then $C_*\le\Wf\le\Xi^{(b-1)/r}\BT$. On the trees of Theorem~\ref{thm:path}(3) both inequalities are equalities.
\item Let $T$ have depth at most $n$. If $q>1$, then $C_*\le\Wf\le(n+1)^{(b-1)/r}\BT$. If $q<1$, then $\BT\le(n+1)^{(1-b)/r}C_*$. For $n\ge1$ the inequalities with the factor $n+1$ are strict if $q>1$ and $\Wf<\infty$, or if $q<1$ and $C_*<\infty$.
\item For fixed $n$ the trees of Theorem~\ref{thm:path}(3) satisfy $C_*=\Wf$ and $\Wf/\BT\to(n+1)^{(b-1)/r}$ as $D\to\infty$. In particular the factors in (2) are best possible, also for $C_*$.
\end{enumerate}
\end{corollary}

\begin{proof}
(1) The first inequality is (T1) and the second is Theorem~\ref{thm:path}(1). On the trees of Theorem~\ref{thm:path}(3), $t_i$ and $\beta_{ix}$ depend only on the level of $i$. The formula for $F$ in the proof of Theorem~\ref{thm:path} shows that $F$ takes one value on the leaves, which carry $\mu$. Then (T1) gives $C_*=\Wf$ for every $q\ne1$. Theorem~\ref{thm:path}(3) gives equality in the second inequality.

(2) The sum $F(x)=\sum_{i\in P(x)}t_i\lambda_{ix}$ has at most $n+1$ terms. Let $q>1$. The power mean inequality gives $F(x)^b\le(n+1)^{b-1}\sum_{i\in P(x)}t_i^b\lambda_{ix}^b$. We multiply by $\mu(x)$ and sum over $x$. Since $\lambda_{ii}=1$ and $\lambda_{ix}=1-\beta_z^\theta$ for $x\in S(z)$ with $z\in\ch(i)$, this gives $\Wf^r\le(n+1)^{b-1}\sum_it_i^b\big(\mu(i)+\sum_{z\in\ch(i)}M(z)(1-\beta_z^\theta)^b\big)$. For $b>1$ and $0\le y\le1$ we have $(1-y)^b\le1-y^b$, with strict inequality for $0<y<1$. With $y=\beta_z^\theta$ and $\theta b=d-1$ the bracket is at most $\mu(i)+\sum_zM(z)(1-\beta_z^{d-1})=M(i)\mathcal Q(i)$, because $\mu(i)+\sum_zM(z)=M(i)$. Now \eqref{eq:Bsplit} gives $\Wf^r\le(n+1)^{b-1}\BT^r$. The bound for $C_*$ is (T1). Let $n\ge1$ and $\Wf<\infty$. Then $\BT\le\Wf$ by (T5) and (T1). If some vertex $i$ has a child $z$ with $\beta_z<1$, the bracket of $i$ is strictly smaller than $M(i)\mathcal Q(i)$, since $t_i>0$. Otherwise every vertex has at most one child, which carries its whole tail. Then $\mu$ is a point mass at the last vertex $x$ of a chain with at most $n+1$ vertices. In this case $F(x)=t_x$. The power mean step is then strict because $n\ge1$.

Let $q<1$, let $g\ge0$ and put $u_i=g(i)^p\sigma(i)$. Since $\#P(x)\le n+1$, concavity and (T3) give
\[
\sum_x\mu(x)H(x)^q\ge(n+1)^{q-1}\sum_x\mu(x)\sum_{i\in P(x)}\big(g(i)\sigma(i)\big)^q=(n+1)^{q-1}\sum_iM(i)\sigma(i)^{q/p'}u_i^{q/p}.
\] On a finite set of vertices let $u_i$ be proportional to $M(i)^d\sigma(i)^b$. H\"older's inequality with the exponents $p/q$ and $r/q$ is then an equality. With $(q-1)r/q=b-1$ this gives $C_*^r\ge(n+1)^{b-1}\sum_iM(i)^d\sigma(i)^b$, first over that set and then over all vertices. For $0<b<1$ we have $\sigma(i)^b\ge\Sigma(i)^b-\Sigma(i^-)^b$, with strict inequality for $i\ne o$. This gives $C_*^r\ge(n+1)^{b-1}\BT^r$. Let $n\ge1$ and $C_*<\infty$. If some $i\ne o$ has $M(i)>0$, the last step is strict, since the series are finite. Otherwise $\mu=c\,\delta_o$ and $C_*^r=\BT^r=c^d\sigma(o)^b$, while $(n+1)^{b-1}<1$.

(3) By the proof of (1) and by Theorem~\ref{thm:path}(3), $C_*=\Wf$ and $\Wf^r/\BT^r=\Xi^{b-1}$ with $\Xi=1+n\Lambda_D^h\mathcal Q_D^{1-h}$. Since $\theta>0$ and $d>1$, $\Lambda_D$ and $\mathcal Q_D$ tend to $1$ as $D\to\infty$. Then $\Xi\to n+1$.
\end{proof}

\begin{remark}\label{rem:normXi}
For $q<1$ Theorem~\ref{thm:path}(2) reads $\BT^r\le\Xi^{1-b}\Wf^r$. The norm $C_*$ cannot replace $\Wf$ there. Equivalently, the factor $n+1$ in Corollary~\ref{cor:depth}(2) cannot be replaced by $\Xi$. Let $p=2$ and $q=1/2$. Then $\theta=1$, $r=2/3$, $b=1/3$, $d=4/3$ and $h=-1/2$. Let $T$ consist of a root $o$ and two leaves $x_1,x_2$ with $\sigma=(1,3/20,30000)$ and $\mu=(0,49/50,1/50)$ in this order. Put $\tau=49/50$ and $\mathcal Q(o)=1-\tau^{4/3}-(1-\tau)^{4/3}$. The sum defining $\Xi$ is larger at $x_1$ than at $x_2$. Evaluation gives
\begin{gather*}
\Xi=1+\frac{\mathcal Q(o)^{3/2}}{(1-\tau)^{1/2}}=1.02174731\ldots,\\
\BT^r=1+\tau^{4/3}\Big(\Big(\frac{23}{20}\Big)^{1/3}-1\Big)+(1-\tau)^{4/3}\big(30001^{1/3}-1\big)=1.20968166\ldots.
\end{gather*}
To bound $C_*$ from above let $g\ge0$ with $\sum g^2\sigma=1$. Put $H_i=H(x_i)$ and $v=399/400$. The Cauchy--Schwarz inequality gives
\[
\Big(\sum_{i=1}^2\mu(x_i)H_i^{1/2}\Big)^2\le A\big(vH_1+(1-v)H_2\big),\qquad A=\frac{\tau^2}v+\frac{(1-\tau)^2}{1-v}=\frac{64}{57}.
\]
Also $vH_1+(1-v)H_2=\sum_yg(y)\sigma(y)c_y$ with $c_o=1$, $c_{x_1}=v$ and $c_{x_2}=1-v$. The Cauchy--Schwarz inequality in $\ell^2(\sigma)$ bounds this sum by $B^{1/2}$ with $B=\sum_yc_y^2\sigma(y)=4277603/3200000$. Since $C_*^r=(C_*^{1/2})^{4/3}$, we get $C_*^r\le(A^2B)^{1/3}=1.19001813\ldots$. These values give $\BT^r>1.002\,\Xi^{1-b}C_*^r$. On the same tree $\Wf^r=1.19462\ldots$ and $\Xi^{b-1}\BT^r=1.19245\ldots$, in accordance with Theorem~\ref{thm:path}(2). The online supplement checks all decimal digits in this remark by exact rational interval arithmetic.
\end{remark}

\section*{Statements and Declarations}
\noindent\emph{Funding.} No funding was received for this work.

\noindent\emph{Competing interests.} The author has no competing interests to declare.

\begin{sloppypar}\noindent\emph{Data availability.} No external datasets were used or analyzed. The online supplement contains Python~3 scripts with fixed seeds. They check selected cases of Theorems~\ref{thm:WB}, \ref{thm:BC}, \ref{thm:gap}, \ref{thm:Weq}, \ref{thm:lineeqq1} and \ref{thm:path}, Propositions~\ref{prop:BdA}, \ref{prop:direct}, \ref{prop:revK}, \ref{prop:rigidq1}, \ref{prop:Jensen} and \ref{prop:stab}, Corollaries~\ref{cor:dist}, \ref{cor:linegap}, \ref{cor:distq1}, \ref{cor:linegapq1} and \ref{cor:depth} on pseudo-random chains, trees and discretized half-line data. They also illustrate Remarks~\ref{rem:diffuse} and \ref{rem:quadorder} by quadrature and on fixed chains. A further script checks the digits in Remark~\ref{rem:normXi} by exact rational interval arithmetic. These checks are diagnostic. No proof relies on them.\end{sloppypar}

\medskip
\section*{Declaration of AI}
During the preparation of this manuscript, the author used Hark to assist with language editing, to improve the clarity and organization of the exposition, to prepare the \LaTeX{} source and to provide supportive checks of certain mathematical calculations and arguments. All mathematical statements, proofs, derivations, and conclusions were written and verified by the author, who takes full responsibility for the content.

\end{document}